\documentclass[10pt,reqno]{amsart}
\usepackage[letterpaper,margin=1.08in,headheight=15pt]{geometry}
\usepackage{amsmath,amssymb,amsfonts,amsthm,mathtools,bm}
\usepackage{microtype}
\usepackage{xcolor,etoolbox}

\usepackage[round]{natbib}

\usepackage{xurl}
\usepackage[hidelinks]{hyperref}
\usepackage{enumitem}
\usepackage{mathrsfs}
\usepackage{float}
\usepackage{graphicx}
\usepackage{booktabs}
\usepackage{array}
\usepackage{dsfont}
\allowdisplaybreaks[2]
\numberwithin{equation}{section}
\newtheorem{theorem}{Theorem}[section]
\newtheorem{proposition}[theorem]{Proposition}
\newtheorem{lemma}[theorem]{Lemma}
\newtheorem{corollary}[theorem]{Corollary}
\theoremstyle{remark}
\newtheorem{remark}[theorem]{Remark}

\newcommand{\R}{\mathbb{R}}
\newcommand{\E}{\mathbb{E}}

\newcommand{\cG}{\mathcal{G}}
\newcommand{\cF}{\mathcal{F}}
\newcommand{\cK}{\mathcal{K}}
\newcommand{\TV}{\mathrm{TV}}
\newcommand{\op}{\mathrm{op}}
\newcommand{\Frob}{\mathrm{F}}
\newcommand{\dd}{\mathrm{d}}
\newcommand{\Ind}{I_{n}^{\mathrm{d}}}
\newcommand{\IcT}{I_{T_{n}}^{\mathrm{c}}}
\newcommand{\Ud}{U_{n}^{\mathrm{d}}}
\newcommand{\Hd}{H_{T_{n}}^{\theta_{0}}}

\DeclareMathOperator{\tr}{tr}

\AtBeginDocument{
  \setlength{\abovedisplayskip}{6pt plus 2pt minus 2pt}
  \setlength{\belowdisplayskip}{6pt plus 2pt minus 2pt}
  \setlength{\abovedisplayshortskip}{0pt plus 1pt}
  \setlength{\belowdisplayshortskip}{4pt plus 1pt minus 1pt}
}

\title[LAN for CKLS drift parameters]{Local Asymptotic Normality for CKLS Drift Parameters under High-Frequency Sampling}
\author{Boyuan Ning}
\address{Graduate School of Fundamental Science and Engineering, Waseda University, 3-4-1 Okubo, Shinjuku-ku, Tokyo 169-8555, Japan}
\email{ningboyuan@akane.waseda.jp}
\urladdr{https://orcid.org/0009-0008-6118-0582}
\author{Yasutaka Shimizu}
\address{Graduate School of Fundamental Science and Engineering, Waseda University, 3-4-1 Okubo, Shinjuku-ku, Tokyo 169-8555, Japan}
\email{shimizu@waseda.jp}
\urladdr{https://orcid.org/0000-0003-3479-1149}
\begin{document}

\begin{abstract}
We establish local asymptotic normality (LAN) for the exact likelihood of a CKLS diffusion with unknown drift parameters and known volatility scale and elasticity $\gamma\in(1/2,1)$, observed at high frequency over a growing horizon from a fixed positive state. The volatility $\sigma x^{\gamma}$ degenerates at zero and is not Lipschitz there, and the score multiplier is singular at zero, so uniformly elliptic LAN theory does not apply; we work instead with time-uniform positive and negative moments. Finite-horizon Girsanov differentiation identifies the discrete score as the conditional expectation of the path score. An It\^o primitive and exact semigroup centering bound the mean-square score-recovery error by $CT_{n}\Delta_{n}^{2}$, with a constant independent of the horizon, so that the Fisher information lost per unit time is $O(\Delta_{n}^{2})$. Conditional-likelihood transfer then yields LAN for both drift parameters at rate $\sqrt{T_{n}}$ under $\Delta_{n}\to0$ and $T_{n}=n\Delta_{n}\to\infty$ alone, with the continuous-observation information matrix, uniformly on compact parameter sets. Because the drift is affine, a closed-form weighted least-squares estimator attains the LAN bound in the same regime, uniformly on compact sets; its estimating function loses information of order $\Delta_{n}$ per unit time, against $O(\Delta_{n}^{2})$ for the exact likelihood.
\end{abstract}
\maketitle

\section{Introduction}\label{sec:introduction}
The Chan--Karolyi--Longstaff--Sanders (CKLS) family provides a standard class of mean-reverting diffusion models with state-dependent volatility \citep{Chan1992}. We consider its constant-elasticity-of-variance (CEV) specification
\begin{equation}\label{eq:intro-model}
    \dd X_{t}=\kappa(\mu-X_{t})\dd t+\sigma X_{t}^{\gamma}\dd W_{t}, \qquad X_{0}=x_{0}>0,
\end{equation}
where $\sigma>0$ and $\gamma\in(1/2,1)$ are known and $\theta=(\mu,\kappa)^{\top}\in(0,\infty)^{2}$ is unknown. For this range of the elasticity, the diffusion remains strictly positive by Feller's boundary classification, but the volatility degenerates at zero and its state derivative, $\sigma\gamma x^{\gamma-1}$, is singular there.

We study drift estimation from an increasingly fine and increasingly long sample
\begin{equation}\label{eq:intro-sampling}
    X_{0},X_{\Delta_{n}},\ldots,X_{n\Delta_{n}},\qquad \Delta_{n}\to0, \quad T_{n}=n\Delta_{n}\to\infty.
\end{equation}
The central questions are how much information about the drift is retained by discrete sampling and whether an explicit estimator can attain the corresponding efficiency bound. We address these questions for the exact sampled experiment determined by the transition law $p_{t}^{\theta}(x,\dd y)$. Establishing local asymptotic normality (LAN) for this experiment identifies the asymptotic information bound against which feasible estimators can be assessed.

\textbf{Approach.} Our proof is organized around quantitative recovery of the continuous-path score from the observation grid. Although the transition density is not available in closed form, total-variation differentiation of finite-horizon Girsanov likelihoods identifies the exact discrete score as the conditional expectation of the continuous-path score. No pointwise parameter differentiation of a selected transition-density version is required. Malliavin integration by parts provides an alternative route to the same score representation, with regularization near zero as in \citet{Tsumurai2020}. The $L^{2}$-projection property then reduces score recovery to the construction of a grid-measurable comparison statistic.

An It{\^o} primitive expresses the path score in terms of observed endpoints and a time integral. Exact semigroup centering makes the interval errors orthogonal. Time-uniform positive and inverse moment bounds control the singular score multiplier and the terms arising in the recovery argument, starting from a fixed positive initial state (Lemma~\ref{lem:longtime-moments}). Together, these ingredients yield
\[
	\E_{0}\big[\|\Hd-\Ud(\theta_{0})\|^{2}\big]\leq CT_{n}\Delta_{n}^{2},
\]
where $C$ is independent of the observation horizon and can be chosen uniformly on compact parameter sets (see \eqref{eq:recovery}).

Orthogonality yields a mean-square error bound that grows only linearly with $T_{n}$. Consequently, $(\Hd-\Ud(\theta_{0}))/\sqrt{T_{n}}$ converges to zero in $L^{2}$ as $\Delta_{n}\to0$, without an additional mesh--horizon condition. A grid-measurable approximation of the path log-likelihood ratio, together with conditional-likelihood transfer and uniform integrability, then transfers continuous-observation LAN to the exact sampled experiment. The compact-uniform estimates also provide the basis for uniform LAN. The recovery argument uses moment bounds and semigroup identities without quantitative transition-density estimates.

\textbf{Contributions.}
\begin{enumerate}
\item[(i)] \emph{Exact discrete LAN} (Theorem~\ref{thm:main-lan}): under \eqref{eq:intro-sampling} alone and from a fixed positive initial state, the exact sampled experiment is LAN at rate $\sqrt{T_{n}}$ with the continuous-observation information matrix. Thus high-frequency sampling preserves the first-order information for drift inference.

\item[(ii)] \emph{Quantitative score recovery} (Theorem~\ref{thm:main-recovery}): the bound \eqref{eq:recovery}, together with an exact information-loss identity, gives an $O(\Delta_{n}^{2})$ upper bound on the Fisher information lost per unit time. This quantifies information preservation beyond the qualitative LAN limit.

\item[(iii)] \emph{Uniform LAN} (Theorem~\ref{thm:ulan}): the local asymptotic description holds uniformly on compact parameter sets, including moving base points that converge at an arbitrary rate.

\item[(iv)] \emph{Efficient explicit estimation} (Proposition~\ref{prop:explicit} and Corollary~\ref{cor:uniformeff}): the exact affine conditional mean yields a closed-form weighted least-squares estimator that attains the LAN bound under the same sampling conditions, uniformly on compact parameter sets. Its computation requires neither transition densities nor numerical optimization.
\end{enumerate}

A finer comparison distinguishes information lost through sampling from the additional loss associated with linear use of this particular estimating function (Proposition~\ref{prop:infoPsi}). The latter is of order $\Delta_{n}$ per unit time, whereas the sampling loss is bounded by $O(\Delta_{n}^{2})$. Both losses vanish per unit time, explaining why the additional loss is compatible with first-order efficiency.

\textbf{Related results.} Table~\ref{tab:literature} summarizes closely related results. For uniformly elliptic ergodic diffusions, \citet{Gobet2002} established discrete-observation LAN
under \eqref{eq:intro-sampling}. \citet{TranNgo2022} extended this Malliavin-calculus approach to drift LAMN for multidimensional inhomogeneous diffusions, covering ergodic and non-ergodic cases. For the CIR model, corresponding to $\gamma=1/2$, \citet{BenAlaya2020} proved discrete-observation LAN under restrictions on the index $r=2\kappa\mu/\sigma^{2}$, while \citet{Ning2026CIR} established it under \eqref{eq:intro-sampling} and $r>1$. Remark~\ref{rem:cir} explains the changes in moment requirements and proof steps at $\gamma=1/2$.

For CKLS-type models, continuous-observation inference, including LAN and sequential estimation, is developed in \citet{Mishura2022} and \citet{BuiNgoTran2026}. \citet{MazzonettoNieto2025} established LAN for threshold CKLS processes under continuous observation and asymptotic normality of discretized (quasi-)likelihood drift estimators under a stationary start and $T_{n}\Delta_{n}\to0$. These results provide the continuous-observation and discretized-estimation background for our study of the exact sampled experiment.

On the estimation side, \citet{Masuda2005} studied trajectory-fitting and least-squares drift estimators for ergodic processes with a general driving noise, without requiring identification of that noise. For diffusion-type noise, his conditions for $\sqrt{T_{n}}$-consistency and asymptotic normality include $T_{n}\Delta_{n}=O(1)$ and $T_{n}\Delta_{n}\to0$, respectively. \citet{Sorensen2024} developed high-frequency efficiency theory for martingale estimating functions under global Lipschitz and polynomial-growth conditions. For the CIR model, \citet{CHM24} constructed explicit drift estimators under $r>5$ and a stationary start, with asymptotic covariance equal to the inverse of the continuous-observation information matrix. Their H{\'a}jek--Le Cam efficiency argument invokes the LAN result of \citet{BenAlaya2020} under the stronger condition $r>(11+\sqrt{89})/2$. Section~\ref{sec:explicit} discusses these connections and the distinction between attaining this covariance and establishing LAN-based efficiency. 

For likelihood approximation, \citet{AitSahalia2002} uses a Lamperti transformation to obtain unit diffusion and constructs Hermite expansions of transition densities. For \eqref{eq:intro-model}, the transformed drift is singular at zero, so boundary control remains necessary after this transformation.

The quantitative information comparison connects with two further lines of work. The small-mesh expansions of the fixed-$\Delta$ MLE
asymptotic variance in \citet{AitSahaliaMykland2003} identify the quadratic cost of discrete sampling for drift estimation with known diffusion coefficient, including its coefficient in that framework (see Remark~\ref{rem:sharp}). Under a stationary start, the order $T_{n}\Delta_{n}^{2}$ of the score-recovery error can also be obtained from the occupation-time bounds of \citet{AltmeyerChorowski2018}, combined with the primitive representation and conditional projection (see Remark~\ref{rem:AC}).

\begin{table}[H]
\centering
\footnotesize
\setlength{\captionindent}{0pt}
\renewcommand{\arraystretch}{1.15}
\caption{Results on drift parameters from high-frequency observations over a growing horizon, unless stated otherwise. ``LAN/LAMN'' refers to the likelihood of the exact sampled experiment; $r=2\kappa\mu/\sigma^{2}$.}\label{tab:literature}
\begin{tabular}{@{}
>{\raggedright\arraybackslash}p{3.0cm}
>{\raggedright\arraybackslash}p{3.4cm}
l
>{\raggedright\arraybackslash}p{4.6cm}
@{}}
\toprule
Reference & Model & Sampling & Result\\
\midrule
\citet{Gobet2002} & Lipschitz, elliptic, ergodic & $\Delta_{n}\to0$, $T_{n}\to\infty$, fixed $x_{0}$ & LAN\\
\citet{TranNgo2022} & Lipschitz, elliptic, ergodic, inhomogeneous & $\Delta_{n}\to0$, $T_{n}\to\infty$, fixed $x_{0}$ & LAN\\
\citet{BenAlaya2020} & CIR, restricted $r$ & $\Delta_{n}\to0$, $T_{n}\to\infty$, fixed $x_{0}$ & LAN\\
\citet{Ning2026CIR} & CIR, $r>1$ & $\Delta_{n}\to0$, $T_{n}\to\infty$, fixed $x_{0}$ & LAN\\
\citet{MazzonettoNieto2025} & threshold CKLS & $T_{n}\Delta_{n}\to0$, stationary & asymptotic normality of discretized (Q)MLE\\
\citet{Sorensen2024} & Lipschitz, ergodic & $\Delta_{n}\to0$, $T_{n}\to\infty$, general $X_{0}$ & efficient martingale estimating functions\\
\citet{CHM24} & CIR, $r>5$ & $\Delta_{n}\to0$, $T_{n}\to\infty$, stationary & explicit estimator, asymptotic covariance $I^{-1}$\\
\citet{AitSahaliaMykland2003} & general drift, known diffusion coeff. & fixed $\Delta$, stationary & expansion of MLE variance in $\Delta$\\
\midrule
This paper & CKLS, $\gamma\in(1/2,1)$ & $\Delta_{n}\to0$, $T_{n}\to\infty$, fixed $x_{0}$ & LAN, uniform LAN; $CT_{n}\Delta_{n}^{2}$ recovery; efficient explicit estimator\\
\bottomrule
\end{tabular}
\end{table}

\textbf{Organization.} Section~\ref{sec:model-main} states the results, including the uniform version in Theorem~\ref{thm:ulan}. Sections~\ref{sec:score-law}--\ref{sec:lanproof} prove score identification, quantitative recovery, information convergence and LAN, and Section~\ref{sec:ulan} proves Theorem~\ref{thm:ulan}. Section~\ref{sec:explicit} studies the explicit estimator and its efficiency, pointwise and uniformly on compact parameter sets. The Appendix establishes positive recurrence and the ergodic theorem, records finite-horizon properties of the solution, including the existence of transition densities for \eqref{eq:intro-model}, and constructs a version of the one-step score that is jointly measurable in the initial and terminal states, so that the exact discrete score of Section~\ref{sec:score-law} is a well-defined random vector.

\section{Model, exact scores, and main results}\label{sec:model-main}
\subsection{Observation laws and notation}
We use the canonical continuous-path space, with coordinate-process law $P_{\theta}^{\mathrm{c},T}$.

On the canonical path space, let $\cF_{t}=\sigma(X_{s}:0\leq s\leq t)$. Likelihood identities are stated on the canonical sigma-fields; the usual augmentation under the relevant parameter law is understood when applying stochastic calculus. For the observation grid $t_{i}=i\Delta_{n}$, write $\mathbf{X}_{n}=(X_{t_{0}},\ldots,X_{t_{n}})$, $\cG_{n}=\sigma(\mathbf{X}_{n})$. We denote by $P_{\theta}^{\mathrm{d},n}$ the law of
$\mathbf{X}_{n}$ under $P_{\theta}^{\mathrm{c},T_{n}}$. The deterministic initial value makes the first coordinate noninformative. We write $\E_{\theta}$ for expectation under parameter $\theta$ and $\E_{0}$ for $\E_{\theta_{0}}$; $\theta_{0}=(\mu_{0},\kappa_{0})^{\top}$ remains fixed in the asymptotic statements, except in Subsection~\ref{subsec:ulan} and Section~\ref{sec:ulan}, where the base point may move with $n$.

For fixed $T$ and $\theta$, let $W^{\theta}$ be the innovation Brownian motion recovered from the canonical path:
\begin{equation}\label{eq:innovation}
    W_{t}^{\theta}=\int_{0}^{t}\frac{\dd X_{s}-\kappa(\mu-X_{s})\dd s}{\sigma X_{s}^{\gamma}}.
\end{equation}
Define the vector field, the corresponding path weight, and its bracket matrix by
\begin{equation}\label{eq:g-general}
    g_{\theta}(x)=\frac{1}{\sigma x^{\gamma}}
    \begin{pmatrix}
        \kappa\\\mu-x
    \end{pmatrix},
    \qquad H_{T}^{\theta}=\int_{0}^{T}g_{\theta}(X_{s})\dd W_{s}^{\theta}, \qquad V_{T}^{\theta}=\int_{0}^{T}g_{\theta}(X_{s})g_{\theta}(X_{s})^{\top}\dd s.
\end{equation}
All integrals are well-defined in $L^{2}$ on finite horizons. Here and below, equality between observed scores is understood almost surely for the corresponding observation law, not necessarily as a pointwise equality for arbitrarily selected versions of densities.

For any parameter-independent observation map $Y=\mathcal{O}(X)$ on a finite path interval, write $Q_{\theta}$ for its law. We call $s_{\theta,\chi}$ the law score if the signed coordinate derivative of $Q_{\theta}$ is absolutely continuous with respect to $Q_{\theta}$ and has Radon--Nikod{\'y}m derivative $s_{\theta,\chi}$. Section~\ref{sec:score-law} establishes this property in total variation. For the complete grid observation $\mathbf{X}_{n}$, we denote the vector law score by $\Ud(\theta)$.

\subsection{Finite-grid score representation}
\begin{theorem}[Exact observation score]\label{thm:main-score}
Under \eqref{eq:intro-model}, for every $\theta\in\Theta=(0,\infty)^{2}$ and every fixed finite grid,
\[
    \Ud(\theta)=\E_{\theta}\big[H_{T_{n}}^{\theta}\mid\cG_{n}\big]=\sum_{i=1}^{n}s_{\theta}(\Delta_{n},X_{t_{i-1}},X_{t_{i}}) \quad P_{\theta}\text{-a.s.},
\]
where the exact one-step score admits a version jointly measurable in $(x,y)$ for each fixed $t>0$ and $\theta\in\Theta$:
\begin{equation}\label{eq:main-onestep}
    s_{\theta}(t,x,y)=\E_{x}^{\theta}\Big[\int_{0}^{t}g_{\theta}(X_{s})\dd W_{s}^{\theta}\mid X_{t}=y\Big].
\end{equation}
The vector $\Ud(\theta)$ is centered and square-integrable. If $p_{t}^{\theta}(x,y)$ is a transition density, then its $L^{1}$ parameter derivative satisfies $\dot{p}_{t,\chi}^{\theta}(x,y)=p_{t}^{\theta}(x,y)s_{\theta,\chi}(t,x,y)$ almost everywhere.
\end{theorem}
The representation \eqref{eq:main-onestep} is exact but not explicit in the two endpoints; Section~\ref{sec:score-law} proves it by finite-horizon Girsanov differentiation.

\subsection{Quantitative information recovery}
Let $\pi_{0}$ be the invariant law under $\theta_{0}$. It has all positive and negative polynomial moments. Put
\[
    m_{j}=\int_{0}^{\infty}x^{j-2\gamma}\pi_{0}(\dd x), \quad j=0,1,2,
\]
and define
\begin{equation}\label{eq:info-matrix}
    I_{0}=\int_{0}^{\infty}g_{\theta_{0}}(x)g_{\theta_{0}}(x)^{\top}\pi_{0}(\dd x)=\frac{1}{\sigma^{2}}
    \begin{pmatrix}
        \kappa_{0}^{2}m_{0}&\kappa_{0}(\mu_{0}m_{0}-m_{1})\\
        \kappa_{0}(\mu_{0}m_{0}-m_{1})&\mu_{0}^{2}m_{0}-2\mu_{0}m_{1}+m_{2}
    \end{pmatrix}.
\end{equation}
We also define the continuous-path and exact discrete information matrices at the true parameter by
\[
    I_{T}^{\mathrm{c}}=\E_{0}\big[H_{T}^{\theta_{0}}(H_{T}^{\theta_{0}})^{\top}\big], \qquad \Ind=\E_{0}\big[\Ud(\theta_{0})\Ud(\theta_{0})^{\top}\big].
\]
\begin{theorem}[Quantitative score and information recovery]\label{thm:main-recovery}
There exists $C<\infty$, depending on the fixed parameter and initial state but not on the grid, such that, whenever $\Delta_{n}\leq 1$,
\begin{equation}\label{eq:recovery}
    \E_{0}\big[\|\Hd-\Ud(\theta_{0})\|^{2}\big]\leq CT_{n}\Delta_{n}^{2}.
\end{equation}
For every finite grid there is the exact, positive-semidefinite information-loss identity
\[
    \IcT-\Ind=\E_{0}\big[(\Hd-\Ud(\theta_{0}))(\Hd-\Ud(\theta_{0}))^{\top}\big]\succeq0,
\]
and, consequently,
\[
    \frac{1}{T_{n}}\big\|\IcT-\Ind\big\|_{\op}\leq C\Delta_{n}^{2}.
\]
Under $\Delta_{n}\to0$ and $T_{n}=n\Delta_{n}\to\infty$,
\[
    \frac{\Ind}{T_{n}}\longrightarrow I_{0}, \qquad I_{0}\succ0.
\]
\end{theorem}
No matching lower bound is proved; see Remark~\ref{rem:sharp}.

\subsection{LAN for the true sampled experiment}
\begin{theorem}[Joint LAN for the exact discrete law]\label{thm:main-lan}
Assume that $\Delta_{n}\to0$ and $T_{n}=n\Delta_{n}\to\infty$. At each fixed $\theta_{0}\in\Theta$, set
\[
    Z_{n}=\frac{\Ud(\theta_{0})}{\sqrt{T_{n}}}.
\]
Then
\[
    Z_{n}\Longrightarrow\mathcal{N}_{2}(0,I_{0}).
\]
For every $u\in\R^{2}$, with $\theta_{T_{n}}(u)=\theta_{0}+u/\sqrt{T_{n}}$,
\begin{equation}\label{eq:main-lan}
    \log\frac{\dd P_{\theta_{T_{n}}(u)}^{\mathrm{d},n}}{\dd P_{\theta_{0}}^{\mathrm{d},n}}(\mathbf{X}_{n})=u^{\top}Z_{n}-\frac{1}{2}u^{\top}I_{0}u+o_{P_{0}}(1).
\end{equation}
More generally, for every deterministic sequence $u_{n}\to u$, with $\theta_{T_{n}}(u_{n})=\theta_{0}+\frac{u_{n}}{\sqrt{T_{n}}}$, the same likelihood expansion holds with center $u_{n}^{\top}Z_{n}-\frac{1}{2}u_{n}^{\top}I_{0}u_{n}$. Since $\theta_{0}$ is an interior point of $\Theta$, for every bounded set $B\subset\R^{2}$, $\theta_{T_{n}}(v)\in\Theta$ for all $v\in B$ and all sufficiently large $n$.
\end{theorem}
The proof is given in Section~\ref{sec:lanproof}: the continuous-path expansion \eqref{eq:exact-path-local} is transferred to the sampled experiment through the restriction identity \eqref{eq:restricted-likelihood}, the observable approximation \eqref{eq:observable-path-approx} and the conditional-likelihood transfer of Lemma~\ref{lem:conditional-transfer}.

\subsection{Uniformity over compact parameter sets}\label{subsec:ulan}
Theorem~\ref{thm:main-lan} is a statement at a fixed true parameter. For statements that hold uniformly over a compact set of parameters, such as uniform asymptotic normality of estimators or uniform local asymptotic minimax bounds, the LAN expansion is needed at base points that move with $n$. 

For $\theta\in\Theta$ and $u\in\R^{2}$ such that $\theta+u/\sqrt{T_{n}}\in\Theta$, write
\[
    \Lambda^{\mathrm{d}}_{n}(\theta;u)=\frac{dP^{\mathrm{d},n}_{\theta+u/\sqrt{T_{n}}}}{dP^{\mathrm{d},n}_{\theta}}(X^{n}), \qquad Z_{n}(\theta)=\frac{U^{\mathrm{d}}_{n}(\theta)}{\sqrt{T_{n}}}, \qquad I(\theta)=\pi_{\theta}\big(g_{\theta} g_{\theta}^{\top}\big),
\]
where $\pi_{\theta}$ is the invariant law under $\theta$; see \eqref{eq:stationary-density}. Thus $I(\theta_{0})=I_{0}$ and $Z_{n}(\theta_{0})=Z_{n}$. We write $P_{\theta}$ and $\E_{\theta}$ for the path law on $[0,T_{n}]$ under $\theta$ and its expectation.

\begin{theorem}[Uniform LAN]\label{thm:ulan}
Assume $\Delta_{n}\to0$ and $T_{n}=n\Delta_{n}\to\infty$, and let $K\subset\Theta$ be compact. The map $\theta\mapsto I(\theta)$ is continuous and positive definite on $\Theta$. Let $\theta_{n}\in K$ be deterministic with $\theta_{n}\to\theta_{*}$, and let $u_{n}\to u$ be a bounded deterministic sequence. Then $\theta_{n}+u_{n}/\sqrt{T_{n}}\in\Theta$ for all sufficiently large $n$, and
\begin{enumerate}
    \item[(i)] $Z_{n}(\theta_{n})\Longrightarrow\mathcal{N}_{2}(0,I(\theta_{*}))$ under $P_{\theta_{n}}$;
    \item[(ii)] $\log\Lambda^{\mathrm{d}}_{n}(\theta_{n};u_{n})=u_{n}^{\top}Z_{n}(\theta_{n})-\frac{1}{2}u_{n}^{\top}I(\theta_{n})u_{n}+o_{P_{\theta_{n}}}(1)$.
\end{enumerate}
\end{theorem}

\begin{remark}[Uniform formulation]\label{rem:ulan}
Since $K$ is compact and $I$ is continuous, Theorem~\ref{thm:ulan} is equivalent to the following: for every $R<\infty$ and $\varepsilon>0$,
\[
    \sup_{\theta\in K}\sup_{\|u\|\leq R}P_{\theta}\Big(\big|\log\Lambda^{\mathrm{d}}_{n}(\theta;u)-u^{\top}Z_{n}(\theta)+\frac{1}{2}u^{\top}I(\theta)u\big|>\varepsilon\Big)\longrightarrow 0,
\]
and $\sup_{\theta\in K}d_{\mathrm{BL}}(\mathcal{L}_{\theta}(Z_{n}(\theta)),\mathcal{N}_{2}(0,I(\theta)))\to0$, where $d_{\mathrm{BL}}$ is the bounded-Lipschitz distance; otherwise a subsequence along which $\theta_{n}\in K$ and $\|u_{n}\|\leq R$ converge would contradict Theorem~\ref{thm:ulan}. Compare the uniform LAMN property in \citet{Shi12} and the uniformly asymptotically normal families of \citet{IH81}. If $\theta_{n}=\theta_{0}+h_{n}/\sqrt{T_{n}}$ with $h_{n}\to h$, the expansion already follows from Theorem~\ref{thm:main-lan} and Le Cam's third lemma; the content of Theorem~\ref{thm:ulan} is the case in which $\theta_{n}$ converges at an arbitrary rate.
\end{remark}

The proof of Theorem~\ref{thm:ulan} is given in Section~\ref{sec:ulan}. Its only new ingredient is a uniform ergodic theorem (Lemma~\ref{lem:uerg}); the remaining steps follow those of Theorem~\ref{thm:main-lan}, with constants that are uniform on $K$.

\section{The exact observation-law score}\label{sec:score-law}
For every positive starting state, the CKLS equation has a unique positive nonexplosive strong solution, $\E_{\theta}[\sup_{t\leq T}X_{t}^{p}+\sup_{t\leq T}X_{t}^{-p}]<\infty$ for all $T<\infty$ and $p>0$, and its transition laws have Lebesgue densities by the Malliavin representation and the Bouleau--Hirsch criterion; see Lemma~\ref{lem:finite-regularity}. We identify the exact score directly through Girsanov differentiation in total variation.

Conditional-score projection and information preservation are classical; see \citet{Pollard2013} for a treatment under differentiability in quadratic mean.

\subsection{Equivalence of finite-horizon path laws}
We first justify the use of Girsanov likelihoods when the drift-change integrand can be unbounded near zero. Work on the canonical positive-path space over $[0,T]$. The Brownian innovation $W^{\theta}$ is given by \eqref{eq:innovation}; the law with parameter $\theta$ is $P_{\theta}^{\mathrm{c},T}$.

\begin{lemma}[Finite-horizon likelihood equivalence]\label{lem:path-equivalence}
For every pair $\theta,\theta_{*}\in\Theta$ and finite $T$, the path laws $P_{\theta}^{\mathrm{c},T}$ and $P_{\theta_{*}}^{\mathrm{c},T}$ are equivalent. With
\[
    r_{\theta,\theta_{*}}(x)=\frac{b_{\theta}(x)-b_{\theta_{*}}(x)}{\sigma x^{\gamma}}, \qquad b_{\theta}(x)=\kappa(\mu-x),
\]
define, for $0\leq t\leq T$,
\[
    \Lambda_{t}^{\theta,\theta_{*}}=\exp\Big\{\int_{0}^{t}r_{\theta,\theta_{*}}(X_{s})\dd W_{s}^{\theta_{*}}-\frac{1}{2}\int_{0}^{t}r_{\theta,\theta_{*}}^{2}(X_{s})\dd s\Big\}.
\]
Then $(\Lambda_{t}^{\theta,\theta_{*}})_{0\leq t\leq T}$ is a strictly positive martingale under $P_{\theta_{*}}^{\mathrm{c},T}$, and
\[
    \frac{\dd P_{\theta}^{\mathrm{c},T}}{\dd P_{\theta_{*}}^{\mathrm{c},T}}=\Lambda_{T}^{\theta,\theta_{*}}, \qquad \E_{\theta_{*}}[\Lambda_{T}^{\theta,\theta_{*}}]=1.
\]
\end{lemma}
\begin{proof}
By localization to positive compact state intervals,
$\Lambda^{\theta,\theta_*}$ is a strictly positive
local martingale under $P_{\theta_{*}}$. Fix $m$ with $x_{0}\in(m^{-1},m)$ and set $\tau_{m}=\inf\{t\leq T:X_{t}\notin(m^{-1},m)\}$, $\inf\varnothing=\infty$. On $[0,T\wedge\tau_{m}]$, the drift-change integrand is bounded, so the stopped exponential satisfies Novikov's condition. Define the probability measure $Q_{m}$ on $\cF_{T}$ by
\[
    \frac{\dd Q_{m}}{\dd P_{\theta_{*}}^{\mathrm{c},T}}=\Lambda_{T\wedge\tau_{m}}^{\theta,\theta_{*}}.
\]
Under $Q_{m}$, the stopped coordinate process has drift $b_{\theta}$ instead of $b_{\theta_{*}}$.

The coefficients are locally Lipschitz on $(0,\infty)$. Extending their restrictions on $[m^{-1},m]$ to globally Lipschitz coefficients gives uniqueness in law of the stopped equation and equality of the stopped-path distributions. Since $\{\tau_{m}>T\}$ is determined by the stopped path, $Q_{m}(\tau_{m}>T)=P_{\theta}^{\mathrm{c},T}(\tau_{m}>T)$. On this event, the stopped and unstopped likelihoods coincide, so
\[
    \E_{\theta_{*}}\big[\Lambda_{T}^{\theta,\theta_{*}}\mathds{1}_{\{\tau_{m}>T\}}\big]=Q_{m}(\tau_{m}>T)=P_{\theta}^{\mathrm{c},T}(\tau_{m}>T).
\]
Positivity, continuity and nonexplosion under $\theta$ imply that the last probability increases to one. Monotone convergence gives $\E_{\theta_{*}}[\Lambda_{T}^{\theta,\theta_{*}}]=1$. A positive local martingale with initial and terminal expectation one on $[0,T]$ is a true martingale. Unstopped Girsanov then produces a weak solution under parameter $\theta$; uniqueness in law identifies the changed measure with $P_{\theta}^{\mathrm{c},T}$. Strict positivity of the density and interchange of the two parameters imply equivalence.
\end{proof}

\subsection{Differentiability of the path and observation laws}
For $\chi\in\{\mu,\kappa\}$, write $\theta_{h}=\theta+he_{\chi}$ and
\[
    H_{T,\chi}^{\theta}=(H_{T}^{\theta})_{\chi}=\int_{0}^{T}g_{\theta,\chi}(X_{s})\dd W_{s}^{\theta}, \qquad V_{T,\chi}^{\theta}=(V_{T}^{\theta})_{\chi\chi}=\int_{0}^{T}g^{2}_{\theta,\chi}(X_{s})\dd s.
\]
Because $b_{\theta}$ is affine in each parameter separately, the likelihood of $\theta_{h}$ relative to $\theta$ is exactly
\[
    \Lambda_{T,\chi}^{\theta}(h)=\exp\Big\{hH_{T,\chi}^{\theta}-\frac{1}{2}h^{2}V_{T,\chi}^{\theta}\Big\}.
\]
\begin{lemma}[An $L^{1}$ path-likelihood derivative]\label{lem:coordinate-L1}
For each fixed $T$ and either coordinate,
\begin{equation}\label{eq:path-l1-derivative}
    \E_{\theta}\Big[\Big|\frac{\Lambda_{T,\chi}^{\theta}(h)-1}{h}-H_{T,\chi}^{\theta}\Big|\Big]\leq |h|\E_{\theta}[V_{T,\chi}^{\theta}]\longrightarrow 0.
\end{equation}
\end{lemma}
\begin{proof}
Set $z_{h}=hH_{T,\chi}^{\theta}-h^{2}V_{T,\chi}^{\theta}/2$. Since $e^z-1-z\geq 0$ and Lemma~\ref{lem:path-equivalence} gives $\E_{\theta}[e^{z_{h}}]=1$, while the It{\^o} integral is centered,
\[
    \E_{\theta}[e^{z_{h}}-1-z_{h}]=\frac{1}{2}h^{2}\E_{\theta}[V_{T,\chi}^{\theta}].
\]
Use $[\Lambda_{T,\chi}^{\theta}(h)-1]/h-H_{T,\chi}^{\theta}=(e^{z_{h}}-1-z_{h})/h-(h/2)V_{T,\chi}^{\theta}$ and take absolute values. This works for both signs of $h$.
\end{proof}

For a signed measure $\nu$ on a standard Borel space $E$, our total variation norm is $\|\nu\|_{\TV}=\sup_{|f|\leq 1}|\int f\dd\nu|$, so if $\nu$ has a density $q$ then $\|\nu\|_{\TV}=\int|q|$. Let $\mathcal{O}$ be a measurable observation map independent of $\theta$, and set $Y=\mathcal{O}((X_{t})_{0\leq t\leq T})$. Denote the law of $Y$ under $P_{\theta}^{\mathrm{c},T}$ by $Q_{\theta}$.

\begin{proposition}[Exact observation-law score]\label{prop:observation-score}
For $\chi\in\{\mu,\kappa\}$, the signed measure
\begin{equation}\label{eq:dotQ}
    \dot{Q}_{\theta,\chi}(B)=\E_{\theta}\big[\mathds{1}_{\{Y\in B\}}H_{T,\chi}^{\theta}\big]
\end{equation}
is the total-variation coordinate derivative of $Q_{\theta}$. It is absolutely continuous relative to $Q_{\theta}$, with
\begin{equation}\label{eq:observation-score}
    \frac{\dd\dot{Q}_{\theta,\chi}}{\dd Q_{\theta}}(y)=\E_{\theta}\big[H_{T,\chi}^{\theta}\mid Y=y\big],\qquad Q_{\theta}\text{-a.e. }y.
\end{equation}
The score is centered and square-integrable.
\end{proposition}
\begin{proof}
For bounded measurable $f$,
\[
    \int f\dd Q_{\theta+he_{\chi}}-\int f\dd Q_{\theta}=\E_{\theta}\big[f(Y)(\Lambda_{T,\chi}^{\theta}(h)-1)\big].
\]
The bound \eqref{eq:path-l1-derivative} proves total-variation differentiability and \eqref{eq:dotQ}. Since $Q_{\theta}(B)=0$ implies $\mathds{1}_{\{Y\in B\}}=0$ almost surely, $\dot{Q}_{\theta,\chi}\ll Q_{\theta}$. Conditioning $H_{T,\chi}^{\theta}$ on $Y$ identifies its Radon--Nikod{\'y}m derivative. Centering and conditional Jensen give
\[
    \int s_{\theta,\chi}\dd Q_{\theta}=0, \qquad \int s_{\theta,\chi}^{2}\dd Q_{\theta}\leq\E_{\theta}\big[(H_{T,\chi}^{\theta})^{2}\big]<\infty.
\]
\end{proof}
When $Q_{\theta}$ admits a density $p_{\theta}$, \eqref{eq:observation-score} further yields $\dot{p}_{\theta,\chi}=p_{\theta}s_{\theta,\chi}$ in $L^{1}(\dd y)$. The same exponential-remainder argument, applied to the two-coordinate Girsanov kernel, shows that $\theta\mapsto Q_{\theta}$ is even jointly Fr{\'e}chet differentiable in total variation; this is not needed below.

\subsection{One-step scores and the finite-sample identity}\label{sec:one-step-score}
For $t>0$, $x>0$ and $\theta\in\Theta$, apply Proposition~\ref{prop:observation-score} with $Y=X_{t}$ under the process started at $x$. Its score is
\[
    s_{\theta}(t,x,y)=\E_{x}^{\theta}\big[H_{t}^{\theta}\mid X_{t}=y\big], \quad H_{t}^{\theta}=\int_{0}^{t}g_{\theta}(X_{s})\dd W_{s}^{\theta}.
\]
The one-step signed parameter derivative kernel is $p_{t}^{\theta}(x,y)s_{\theta,\chi}(t,x,y)\dd y$. A jointly measurable version of $s_{\theta}(t,x,y)$ in $(x,y)$ is obtained by disintegrating a measurable signed Markov kernel with respect to the transition kernel on the standard Borel state space; a proof of the needed kernel measurability is included in Appendix~\ref{measurable}.

For a fixed equally spaced grid $t_{i}=i\Delta_{n}$, $i=0,\ldots,n$, with $T_{n}=n\Delta_{n}$, let
\[
    H_{n,i}^{\theta}=\int_{t_{i-1}}^{t_{i}}g_{\theta}(X_{s})\dd W_{s}^{\theta}, \qquad H_{T_{n}}^{\theta}=\sum_{i=1}^{n}H_{n,i}^{\theta}.
\]
The key point is that the random integral $H_{n,i}^{\theta}$ is a function of the path segment, not of the driving Brownian path outside that interval. Indeed, put
\[
    c_{\theta}(x)=\frac{g_{\theta}(x)}{\sigma x^{\gamma}}=\frac{1}{\sigma^{2}x^{2\gamma}}\begin{pmatrix}\kappa\\\mu-x\end{pmatrix},
\]
and choose a vector primitive $F_{\theta}'=c_{\theta}$. Localized It{\^o} calculus gives
\begin{equation}\label{eq:segment-functional}
    H_{n,i}^{\theta}=F_{\theta}(X_{t_{i}})-F_{\theta}(X_{t_{i-1}})-\int_{t_{i-1}}^{t_{i}}\Big[c_{\theta}(X_{s})b_{\theta}(X_{s})+\frac{\sigma^{2}X_{s}^{2\gamma}}2c_{\theta}'(X_{s})\Big]\dd s.
\end{equation}
Strict positivity allows removal of the localization.

\begin{proposition}[Exact score decomposition on a grid]\label{prop:grid-score}
For every fixed finite grid and parameter $\theta$,
\begin{equation}\label{eq:full-score}
    \E_{\theta}\big[H_{n,i}^{\theta}\mid\cG_{n}\big]=s_{\theta}(\Delta_{n},X_{t_{i-1}},X_{t_{i}}), \quad \Ud(\theta)=\E_{\theta}\big[H_{T_{n}}^{\theta}\mid\cG_{n}\big]=\sum_{i=1}^{n}s_{\theta}(\Delta_{n},X_{t_{i-1}},X_{t_{i}}).
\end{equation}
The one-step terms on the right are square-integrable martingale differences with respect to the observation-time filtration.
\end{proposition}
\begin{proof}
The full-score projection follows by applying Proposition~\ref{prop:observation-score} to $Y=(X_{t_{0}},\ldots,X_{t_{n}})$. To identify each interval projection, first use \eqref{eq:segment-functional} and the Markov property at $t_{i-1}$. For any bounded Borel-measurable function
$\varphi:(0,\infty)\to\R$,
\[
    \E_{\theta}\big[H_{n,i}^{\theta}\varphi(X_{t_{i}})\mid\cF_{t_{i-1}}\big]=\int_{0}^{\infty}s_{\theta}(\Delta_{n},X_{t_{i-1}},y)\varphi(y)P_{\Delta_{n}}^{\theta}(X_{t_{i-1}},\dd y).
\]
For an unbounded $H_{n,i}^{\theta}$ the same identity follows by truncation in $L^{1}$. Next test against products $\prod_{j}f_{j}(X_{t_{j}})$ of bounded measurable functions. The Markov property at $t_{i}$ replaces the future factors by a bounded function of $X_{t_{i}}$, and the previous identity replaces $H_{n,i}^{\theta}$ by $s_{\theta}(\Delta_{n},X_{t_{i-1}},X_{t_{i}})$. A monotone-class argument extends the result to all bounded $\cG_{n}$-measurable tests. Sum the interval conditional expectations to obtain \eqref{eq:full-score}. Finally, conditional centering follows from $\E_{x}^{\theta}[H_{\Delta_{n}}^{\theta}]=0$, and square integrability from conditional Jensen and It{\^o} isometry.
\end{proof}
This completes the proof of Theorem~\ref{thm:main-score}.

\section{Quantitative recovery of the path score}\label{sec:recovery}
\subsection{Long-time moment bounds}
Except in Section~\ref{sec:ulan} and Corollary~\ref{cor:uniformeff}, we work in Sections~\ref{sec:recovery}--\ref{sec:explicit} under the fixed true parameter $\theta_{0}$; Lemma~\ref{lem:longtime-moments} is stated uniformly on compact parameter sets for use there. We write $b_{0}(x)=\kappa_{0}(\mu_{0}-x)$, $\xi(x)=\sigma x^{\gamma}$, and $g_{0}=g_{\theta_{0}}$. The starting point $x_{0}$ is fixed, and constants may depend on $x_{0},\theta_{0},\sigma,\gamma$ but not on the observation horizon or interval index.

The invariant distribution has density
\begin{equation}\label{eq:stationary-density}
    \pi_{\theta}(\dd x)=\mathfrak{C}_{\theta}x^{-2\gamma}\exp\Big\{\frac{2\kappa}{\sigma^{2}}\Big(\frac{\mu x^{1-2\gamma}}{1-2\gamma}-\frac{x^{2-2\gamma}}{2-2\gamma}\Big)\Big\}\dd x, \qquad x>0.
\end{equation}
The scale and speed tests show positive recurrence and uniqueness of $\pi_{\theta}$; the density decays faster than any power at both boundaries. For each $q\in\R$ and fixed positive initial state, the ergodic theorem yields
\begin{equation}\label{eq:ergodic-powers}
    \frac{1}{T}\int_{0}^{T}X_{s}^{q}\dd s\longrightarrow\pi_{\theta}(x^{q}) \quad P_{\theta}\text{-a.s.},\qquad \pi_{\theta}(x^{q})<\infty.
\end{equation}
The recurrence and invariant-moment properties used here are established by the scale--speed calculation in Appendix~\ref{moments}; related CKLS/CEV inference results are discussed in \citet{Mishura2022} and \citet{BuiNgoTran2026}.

\begin{lemma}[Uniform moments]\label{lem:longtime-moments}
For every compact $K\Subset\Theta$ and every $p>0$,
\begin{equation}\label{eq:uniform-moments}
    \sup_{\theta\in K}\sup_{t\geq 0}\E_{\theta}[X_{t}^{p}+X_{t}^{-p}]<\infty.
\end{equation}
\end{lemma}
\begin{proof}
We may assume that $K=[\mu_{-},\mu_{+}]\times[\kappa_{-},\kappa_{+}]$. Let $q\geq 2$ and $V_{q}(x)=x^{q}+x^{-q}$. The generator $\mathcal{L}_{\theta}$ satisfies
\[
    \mathcal{L}_{\theta}x^{q}=q\kappa\mu x^{q-1}-q\kappa x^{q}+\frac{1}{2}q(q-1)\sigma^{2}x^{q-2+2\gamma}, \qquad \mathcal{L}_{\theta}x^{-q}=qx^{-q-1}\Big[-\kappa\mu+\kappa x+\frac{1}{2}(q+1)\sigma^{2}x^{2\gamma-1}\Big].
\]
Because $2\gamma-1>0$ and $\kappa\mu\geq\kappa_{-}\mu_{-}>0$, the bracket is negative near zero uniformly in $\theta\in K$; at infinity $-q\kappa x^{q}$ dominates, because $q-1<q$ and $q-2+2\gamma<q$. Hence there are constants $c_{q},C_{q}>0$ such that $\mathcal{L}_{\theta}V_{q}\leq C_{q}-c_{q}V_{q}$ on $(0,\infty)$ for all $\theta\in K$. Let $\tau_{m}$ be the exit time of $(m^{-1},m)$. It{\^o}'s formula for $e^{c_{q}(t\wedge\tau_{m})}V_{q}(X_{t\wedge\tau_{m}})$, whose stochastic integral is centered, gives
\[
    \E_{\theta}\big[e^{c_{q}(t\wedge\tau_{m})}V_{q}(X_{t\wedge\tau_{m}})\big]\leq V_{q}(x_{0})+C_{q}c_{q}^{-1}(e^{c_{q}t}-1).
\]
Positivity and nonexplosion (Lemma~\ref{lem:finite-regularity}) give $\tau_{m}\uparrow\infty$, and Fatou's lemma yields $\E_{\theta}[V_{q}(X_{t})]\leq e^{-c_{q}t}V_{q}(x_{0})+C_{q}c_{q}^{-1}(1-e^{-c_{q}t})$ uniformly in $\theta\in K$. Since $x^{p}+x^{-p}\leq 2+V_{q}(x)$ for $p\leq q$, this proves \eqref{eq:uniform-moments}.
\end{proof}

\subsection{Recovery by an It{\^o} primitive}
We write $c_{0}=c_{\theta_{0}}=g_{0}/\xi$ for the score multiplier of Subsection~\ref{sec:one-step-score}.

\begin{proposition}[Second-order score-recovery bound]\label{prop:primitive-recovery}
For $0<\Delta_{n}\leq 1$, the bound~\eqref{eq:recovery} holds with a constant $C$ depending on $\theta_{0}$, $x_{0}$, $\sigma$, $\gamma$, but not on $n$ or $T_{n}$:
\[
    \E_{0}\big[\|\Hd-\Ud(\theta_{0})\|^{2}\big]\leq CT_{n}\Delta_{n}^{2}.
\]
\end{proposition}
\begin{proof}
All functions below are evaluated at the fixed true parameter. Write $H_{n,i}=\int_{t_{i-1}}^{t_{i}}g_{0}(X_{s})\dd W_{s}^{\theta_{0}}$, so $\Hd=\sum_{i}H_{n,i}$. Let $F=F_{\theta_{0}}\colon(0,\infty)\to\R^{2}$ be the following choice of the primitive in \eqref{eq:segment-functional}:
\[
    F(x)=\frac{1}{\sigma^{2}}
    \begin{pmatrix}
        \frac{\kappa_{0}x^{1-2\gamma}}{1-2\gamma}\\[2mm]
        \frac{\mu_{0}x^{1-2\gamma}}{1-2\gamma}-\frac{x^{2-2\gamma}}{2-2\gamma}
    \end{pmatrix},
    \qquad F'(x)=c_{0}(x).
\]
The denominators are nonzero because $1/2<\gamma<1$. Set
\[
    A(x)=\mathcal{L}_{0}F(x)=b_{0}(x)c_{0}(x)+\frac{1}{2}\xi^{2}(x)c_{0}'(x).
\]
Each component of $F,A,\mathcal{L}_{0}A$, and $A'\xi$ is a finite linear combination of real powers of $x$. Lemma~\ref{lem:longtime-moments} therefore gives
\begin{equation}\label{eq:primitive-moments}
    \sup_{t\geq 0}\E_{0}\big[\|F(X_{t})\|^{2}+\|A(X_{t})\|^{2}+\|\mathcal{L}_{0}A(X_{t})\|^{2}+\|A'(X_{t})\xi(X_{t})\|^{2}\big]<\infty.
\end{equation}
Localized It{\^o} calculus, followed by removal of the localization, yields
\[
    A(X_{s})-A(X_{r})=\int_{r}^{s}\mathcal{L}_{0}A(X_{v})\dd v+\int_{r}^{s} A'(X_{v})\xi(X_{v})\dd W_{v}^{\theta_{0}}.
\]
To justify this passage, stop on compact state intervals. Positivity and nonexplosion give eventual pathwise agreement on each fixed interval. The drift integrals converge in $L^{2}$ by Cauchy--Schwarz and dominated convergence using \eqref{eq:primitive-moments}; the stochastic integrals converge in $L^{2}$ by It{\^o} isometry. The stopped identities thus identify the displayed identity in $L^{2}$. Consequently, for $h=s-r\in[0,1]$,
\begin{equation}\label{eq:primitive-increment}
    \E_{0}\big[\|A(X_{s})-A(X_{r})\|^{2}\big]\leq 2h\int_{r}^{s}\E_{0}\big[\|\mathcal{L}_{0}A(X_{v})\|^{2}\big]\dd v+2\int_{r}^{s}\E_{0}\big[\|A'(X_{v})\xi(X_{v})\|^{2}\big]\dd v\leq C h.
\end{equation}
The same localization argument for $F$, using $F'\xi=g_{0}$, gives
\[
    H_{n,i}=F(X_{t_{i}})-F(X_{t_{i-1}})-B_{n,i}, \qquad B_{n,i}=\int_{t_{i-1}}^{t_{i}}A(X_{s})\dd s.
\]
Let $P_{h}^{0}$ denote the transition semigroup under $\theta_{0}$ and put
\[
    \widetilde{\cK}_{n,i}=F(X_{t_{i}})-P_{\Delta_{n}}^{0}F(X_{t_{i-1}}), \qquad \widetilde{\cK}_{n}=\sum_{i=1}^{n}\widetilde{\cK}_{n,i}.
\]
The semigroup is applied componentwise. Its values are finite and measurable, since $F$ has polynomial and inverse-polynomial growth and the moment bounds hold from each positive starting state. Conditional Jensen and \eqref{eq:primitive-moments} give square integrability. By the Markov property and $\E_{0}[H_{n,i}\mid\cF_{t_{i-1}}]=0$,
\[
    \widetilde{R}_{n,i}:=H_{n,i}-\widetilde{\cK}_{n,i}=-B_{n,i}+\E_{0}[B_{n,i}\mid\cF_{t_{i-1}}].
\]
Thus these residuals are square-integrable martingale differences.
Conditional projection and \eqref{eq:primitive-increment} imply
\[
    \E_{0}\big[\|\widetilde{R}_{n,i}\|^{2}\big]\leq\E_{0}\big[\|B_{n,i}-\Delta_{n}A(X_{t_{i-1}})\|^{2}\big]\leq\Delta_{n}\int_{t_{i-1}}^{t_{i}}\E_{0}\big[\|A(X_{s})-A(X_{t_{i-1}})\|^{2}\big]\dd s\leq C\Delta_{n}^{3}.
\]
Orthogonality across intervals now gives
\[
    \E_{0}\big[\|\Hd-\widetilde{\cK}_{n}\|^{2}\big]=\sum_{i=1}^{n}\E_{0}\big[\|\widetilde{R}_{n,i}\|^{2}\big]\leq Cn\Delta_{n}^{3}=CT_{n}\Delta_{n}^{2}.
\]
Since $\widetilde{\cK}_{n}\in L^{2}(\cG_{n};\R^{2})$, the best-approximation property of $\Ud(\theta_{0})=\E_{0}[\Hd\mid\cG_{n}]$ proves~\eqref{eq:recovery}.
\end{proof}
The comparison statistic $\widetilde{\cK}_{n}$ is $\cG_{n}$-measurable but depends on the unknown parameter $\theta_{0}$ and its transition semigroup. The recovery argument uses only the scalar primitive and moment bounds, requires no explicit formula for $P^{0}_{h}F$, and imposes no condition coupling $T_{n}$ and $\Delta_{n}$. Section~\ref{sec:explicit} constructs a feasible estimator using the exact conditional mean; its associated estimating function $\Psi_{n}$ satisfies the weaker score-approximation bound in Lemma~\ref{lem:observable}.

\begin{remark}[Stationary start]\label{rem:AC}
Since $F(X_{T_{n}})-F(X_{0})-\Delta_{n}\sum_{i=1}^{n}A(X_{t_{i-1}})$ is $\cG_{n}$-measurable, \eqref{eq:segment-functional} and the best-approximation property of conditional expectation bound $E[\|\Hd-\Ud(\theta_{0}) \|^{2}]$ by the mean-square error of the Riemann sum $\Delta_{n}\sum_{i=1}^{n}A(X_{t_{i-1}})$ for $\int_{0}^{T_{n}}A(X_{s})ds$. If $X_{0}\sim\pi_{0}$, the process is stationary and reversible, so its generator is self-adjoint in $L^{2}(\pi_{0})$, and the semigroup is Feller on $[0,\infty)$, because $0$ is an entrance and $\infty$ a natural boundary; thus Assumption~2.1 of \citet{AltmeyerChorowski2018} holds. Each component of $A$ lies in the form domain, with finite Dirichlet energy $\frac{1}{2}\pi_{0}(\xi^{2}|A_{j}'|^{2})$ by Appendix~\ref{moments} and a smooth cutoff, so their Theorem~2.2 with $s=1$ bounds this error by $CT_{n}\Delta_{n}^{2}$. Their extension to non-stationary starts \citep[Corollary~2.3]{AltmeyerChorowski2018} requires that, for some $T_{0}\geq 0$, the law of $X_{T_{0}}$ have a bounded density with respect to $\pi_{0}$; for deterministic $x_{0}$ this is a bound on $p^{\theta_{0}}_{T_{0}}(x_{0},\cdot)/\pi_{0}$, which the proof of Proposition~\ref{prop:primitive-recovery} does not need. That proof also gives constants that are uniform on compact parameter sets (Lemma~\ref{lem:uconst}).
\end{remark}

\begin{remark}[The square-root case $\gamma=1/2$]\label{rem:cir}
For $\gamma=1/2$, \eqref{eq:intro-model} is the CIR model; put $r=2\kappa_{0}\mu_{0}/\sigma^{2}$. Discrete-observation LAN for its drift under $\Delta_{n}\to0$, $T_{n}\to\infty$ and $r>1$ is proved in \citet{Ning2026CIR}, relaxing the conditions of \citet{BenAlaya2020}. Two steps change. First, in the generator identity for $x^{-q}$ in the proof of Lemma~\ref{lem:longtime-moments}, the diffusion and drift terms are both of order $x^{-q-1}$, the leading coefficient $q[(q+1)\sigma^{2}/2-\kappa\mu]$ is negative only for $q<r-1$, and $\pi_{0}$ is a Gamma law with $\pi_{0}(x^{-q})<\infty$ if and only if $q<r$. Second, the primitive becomes logarithmic, $F(x)=\sigma^{-2}(\kappa_{0}\log x,\mu_{0}\log x-x)^{\top}$, and for $r\notin\{1,2\}$ the functions $A$, $A'\xi$ and $\mathcal{L}_{0}A$ behave like $x^{-1}$, $x^{-3/2}$ and $x^{-2}$ near zero. The proof of Proposition~\ref{prop:primitive-recovery} therefore needs negative moments up to order four and, by the first point, gives $CT_{n}\Delta_{n}^{2}$ for $r>5$. For $r>2$, semigroup centering alone gives $T_{n}^{-1}\E_{0}[\|\Hd-\Ud(\theta_{0})\|^{2}]\leq C\Delta_{n}$ \citep[Lemma~3.1]{Ning2026CIR}; for $1<r\leq 2$, where $A\notin L^{2}(\pi_{0})$, a truncation argument gives $C_{\eta}(\Delta_{n}^{\eta/(\eta+2)}+\Delta_{n})$ for every $\eta\in(0,r-1)$ \citep[Proposition~3.2]{Ning2026CIR}. These are upper bounds; for $\gamma>1/2$ the rate $\Delta_{n}^{2}$ holds without restriction.
\end{remark}

\section{Joint score limit and Fisher-information recovery}\label{sec:information}
\subsection{The limiting information and path-score CLT}
For $\theta_{0}$, the bracket of the continuous local martingale $H^{\theta_{0}}$ equals $V_{T}^{\theta_{0}}$ as in \eqref{eq:g-general}.

\begin{lemma}[Positive information and ergodic bracket]\label{lem:information-positive}
The matrix $I_{0}$ in \eqref{eq:info-matrix} is strictly positive definite, and
\begin{equation}\label{eq:bracket-ergodic}
    \frac{V_{T}^{\theta_{0}}}{T}\longrightarrow I_{0}\qquad P_{0}\text{-a.s. as }T\to\infty.
\end{equation}
\end{lemma}
\begin{proof}
For $z=(z_{\mu},z_{\kappa})^{\top}$,
\begin{equation}\label{eq:info-quadratic}
    z^{\top}I_{0}z=\frac{1}{\sigma^{2}}\int_{0}^{\infty}[\kappa_{0}z_{\mu}+(\mu_{0}-x)z_{\kappa}]^{2}x^{-2\gamma}\pi_{0}(\dd x).
\end{equation}
The invariant density is strictly positive on $(0,\infty)$. If \eqref{eq:info-quadratic} were zero, the affine function in brackets would vanish $\pi_{0}$-almost surely and hence identically. Its slope is $-z_{\kappa}$; the remaining constant is $\kappa_{0}z_{\mu}$. Thus $z=0$ and $I_{0}\succ0$. Equivalently,
\[
    \det(I_{0})=\frac{\kappa_{0}^{2}}{\sigma^{4}}(m_{0}m_{2}-m_{1}^{2})>0
\]
by strict Cauchy--Schwarz for $x^{-\gamma}$ and $x^{1-\gamma}$ in $L^{2}(\pi_{0})$.

To prove \eqref{eq:bracket-ergodic}, define $\bar{m}_{j,T}=\frac{1}{T}\int_{0}^{T}X_{s}^{j-2\gamma}\dd s$, $j=0,1,2$. The entries of $V_{T}^{\theta_{0}}/T$ are given by \eqref{eq:info-matrix} with $m_{j}$ replaced by $\bar{m}_{j,T}$. By \eqref{eq:ergodic-powers}, $\bar{m}_{j,T}\to m_{j}$ almost surely, which proves the asserted convergence.
\end{proof}

\begin{proposition}[Path and exact discrete score CLTs]\label{prop:joint-score-clt}
If $T_{n}\to\infty$, then
\begin{equation}\label{eq:continuous-score-clt}
    \frac{\Hd}{\sqrt{T_{n}}}\Longrightarrow\mathcal{N}_{2}(0,I_{0}).
\end{equation}
If, in addition, $\Delta_{n}\to0$, then
\begin{equation}\label{eq:discrete-score-clt}
    \frac{\Ud(\theta_{0})}{\sqrt{T_{n}}}\Longrightarrow \mathcal{N}_{2}(0,I_{0}).
\end{equation}
\end{proposition}
\begin{proof}
For a fixed $z\in\R^{2}$, $M_{t}^{(z)}=z^{\top}H_{t}^{\theta_{0}}$ is a continuous square-integrable martingale with bracket $\langle M^{(z)}\rangle_{T}=z^{\top}V_{T}^{\theta_{0}}z$. By \eqref{eq:bracket-ergodic}, the normalized bracket converges in probability to $z^{\top}I_{0}z$. The continuous-martingale central limit theorem \citep{JacodShiryaev2003} applies; there are no jump Lindeberg terms. Thus
\[
    \frac{z^{\top}\Hd}{\sqrt{T_{n}}}\Longrightarrow N(0,z^{\top}I_{0}z).
\]
Cram{\'e}r--Wold proves \eqref{eq:continuous-score-clt}. Theorem~\ref{thm:main-recovery}, or Proposition~\ref{prop:primitive-recovery}, gives
\[
    \E_{0}\Big[\Big\|\frac{\Hd-\Ud(\theta_{0})}{\sqrt{T_{n}}}\Big\|^{2}\Big]\leq C\Delta_{n}^{2}\longrightarrow 0.
\]
Slutsky's theorem now yields \eqref{eq:discrete-score-clt}.
\end{proof}

\subsection{Information loss and its time-normalized limit}
\begin{proposition}[Information-loss identity]\label{prop:information-loss}
For every finite grid,
\begin{equation}\label{eq:information-loss}
    \IcT-\Ind=\E_{0}\big[(\Hd-\Ud(\theta_{0}))(\Hd-\Ud(\theta_{0}))^{\top}\big]\succeq0,
\end{equation}
and for $\Delta_{n}\leq 1$,
\begin{equation}\label{eq:information-loss-rate}
    0\leq\frac{1}{T_{n}}\tr(\IcT-\Ind)\leq C\Delta_{n}^{2}, \qquad \frac{1}{T_{n}}\|\IcT-\Ind\|_{\op}\leq C\Delta_{n}^{2}.
\end{equation}
\end{proposition}
\begin{proof}
Write $H=\Hd$, $U=\Ud(\theta_{0})=\E_{0}[H\mid\cG_{n}]$, and $R=H-U$. The residual satisfies $\E_{0}[R\mid\cG_{n}]=0$, so $\E_{0}[RU^{\top}]=0=\E_{0}[UR^{\top}]$. Expanding $\E_{0}[HH^{\top}]$ gives \eqref{eq:information-loss}. The matrix is positive semidefinite, and its trace is exactly $\E_{0}[\|R\|^{2}]$. Proposition~\ref{prop:primitive-recovery} bounds this by $CT_{n}\Delta_{n}^{2}$. For a positive-semidefinite matrix, its operator norm is bounded by its trace.
\end{proof}

\begin{remark}[Sharpness of the order $\Delta_{n}^{2}$]\label{rem:sharp}
For a stationary scalar diffusion with known diffusion coefficient and a scalar drift parameter, \citet[Theorem~2]{AitSahaliaMykland2003} expand the Fisher information of the exact sampled chain at fixed spacing $\Delta$ as $\Delta i^{(1)}+\Delta^{3}i^{(3)}+O(\Delta^{4})$, with $i^{(2)}=0$ and $i^{(3)}$ explicit; a state-dependent diffusion coefficient is reduced to the unit case by the Lamperti transformation \citep[(3.3)--(3.4)]{AitSahaliaMykland2003}. This transformation leaves $g_{0}$, $F$ and $A=\mathcal{L}_{0}F$ unchanged as functions of the original state and maps $A'$ to $\xi A'$. Using the stationary identity $\pi_{0}(b_{0}f+\frac{1}{2}\xi^{2}f')=0$, one finds $i^{(3)}=-\frac{1}{12}z^{\top}\Upsilon_{0}z$ for the submodel $\theta_{0}+tz$, where $\Upsilon_{0}=\pi_{0}(\xi^{2}A'A'^{\top})$, so the information per unit time is $I_{0}-\frac{1}{12}\Delta^{2}\Upsilon_{0}+O(\Delta^{3})$; for the Ornstein--Uhlenbeck process with only $\kappa$ unknown, $\Upsilon_{0}/12=\kappa/6$, as in Remark~\ref{rem:mechanism}(ii). This indicates that the order $\Delta_{n}^{2}$ in Theorem~\ref{thm:main-recovery} cannot be improved in general. Since $F(X_{T_{n}})-F(X_{0})$ is $\cG_{n}$-measurable, \eqref{eq:segment-functional} shows that $\Hd-\Ud(\theta_{0})$ is, up to sign, the error of the best $\cG_{n}$-measurable approximation of $\int_{0}^{T_{n}}A(X_{s})ds$; for Brownian motion on a fixed horizon, the squared error of this approximation is asymptotically $\Delta_{n}^{2}/12$ times the integrated squared gradient of the integrand \citep[Theorem~3]{Altmeyer2023}. Both results concern a different regime, fixed $\Delta$ under a stationary initial law and a fixed horizon, respectively; neither gives the behaviour of $\IcT-\Ind$ in the joint regime $\Delta_{n}\to0$, $T_{n}\to\infty$ from a fixed initial state. We expect $T_{n}^{-1}\Delta_{n}^{-2}(\IcT-\Ind)\to\frac{1}{12}\Upsilon_{0}$ under the conditions of Theorem~\ref{thm:main-lan}, but do not prove the matching lower bound here.
\end{remark}

\begin{lemma}[Uniform integrability of normalized brackets]\label{lem:bracket-UI}
For the Frobenius norm $\|\cdot\|_{\Frob}$,
\[
    \sup_{T>0}\E_{0}\Big[\Big\|\frac{V_{T}^{\theta_{0}}}{T}\Big\|_{\Frob}^{2}\Big]<\infty,
\]
and hence
\begin{equation}\label{eq:bracket-L1}
    \E_{0}\Big[\Big\|\frac{V_{T}^{\theta_{0}}}{T}-I_{0}\Big\|_{\Frob}\Big]\longrightarrow 0.
\end{equation}
\end{lemma}
\begin{proof}
By \eqref{eq:g-general}, $\|g_{0}(x)\|^{4}\leq C(x^{-4\gamma}+x^{4-4\gamma})$, so \eqref{eq:uniform-moments} gives $\sup_{s\geq 0}\E_{0}[\|g_{0}(X_{s})\|^{4}]<\infty$. Jensen's inequality applied to the matrix-valued time average and $\|vv^{\top}\|_{\Frob}^{2}=\|v\|^{4}$ show
\[
    \E_{0}\Big[\Big\|\frac{V_{T}^{\theta_{0}}}{T}\Big\|_{\Frob}^{2}\Big]\leq\frac{1}{T}\int_{0}^{T}\E_{0}\big[\|g_{0}(X_{s})\|^{4}\big]\dd s\leq C.
\]
Thus the normalized brackets are uniformly integrable in $L^{1}$. Their almost-sure convergence in \eqref{eq:bracket-ergodic} improves by Vitali's theorem to \eqref{eq:bracket-L1}.
\end{proof}

\begin{corollary}[Discrete information rate]\label{cor:info-recovery}
Under the sampling assumptions of Theorem~\ref{thm:main-lan},
\[
    \frac{\IcT}{T_{n}}\longrightarrow I_{0}, \qquad \frac{\Ind}{T_{n}}\longrightarrow I_{0}.
\]
In particular, $\Ind\succ0$ for sufficiently large $n$ and $T_{n}(\Ind)^{-1}\to I_{0}^{-1}$.
\end{corollary}
\begin{proof}
Vector It{\^o} isometry gives $I_{T}^{\mathrm{c}}=\E_{0}[V_{T}^{\theta_{0}}]$, so \eqref{eq:bracket-L1} proves the first convergence. The second follows by adding and subtracting $\IcT/T_{n}$ and applying \eqref{eq:information-loss-rate}. Positive definiteness follows from Lemma~\ref{lem:information-positive}.
\end{proof}

\section{Proof of exact discrete LAN}\label{sec:lanproof}
\subsection{Joint local perturbations of the path likelihood}
Fix $\theta_{0}=(\mu_{0},\kappa_{0})^{\top}$ and let $u=(u_{\mu},u_{\kappa})^{\top}$. For $T$ sufficiently large set $\theta_{T}(u)=\theta_{0}+u/\sqrt{T}$. The particular parameterization $b_{\theta}(x)=\kappa(\mu-x)$ is affine in each coordinate but not jointly affine. In fact,
\[
    b_{\theta_{T}(u)}(x)-b_{\theta_{0}}(x)=\frac{d_{u}(x)}{\sqrt{T}}+\frac{\rho_{u}}{T}, \quad d_{u}(x)=\kappa_{0}u_{\mu}+(\mu_{0}-x)u_{\kappa}, \quad \rho_{u}=u_{\mu}u_{\kappa}.
\]
The cross product $\rho_{u}/T$ must be retained in the exact Girsanov likelihood, even though it is asymptotically negligible; the drift-change kernel of Lemma~\ref{lem:path-equivalence} is $r_{\theta_{T}(u),\theta_{0}}(x)=d_{u}(x)/(\sigma x^{\gamma}\sqrt{T})+\rho_{u}/(\sigma x^{\gamma}T)$. By Lemma~\ref{lem:path-equivalence}, the stopped Girsanov argument
and the nonexit property ensure that
\[
    \Lambda_{T}^{\mathrm{c}}(u)=\frac{\dd P_{\theta_{T}(u)}^{\mathrm{c},T}}{\dd P_{\theta_{0}}^{\mathrm{c},T}}=\exp\Big\{\int_{0}^{T}r_{\theta_{T}(u),\theta_{0}}(X_{s})\dd W_{s}^{\theta_{0}}-\frac{1}{2}\int_{0}^{T}r_{\theta_{T}(u),\theta_{0}}^{2}(X_{s})\dd s\Big\}
\]
is a genuine, strictly positive mean-one likelihood ratio. Since $u^{\top}g_{0}(x)=d_{u}(x)/(\sigma x^{\gamma})$, expanding its logarithm gives the exact identity
\begin{equation}\label{eq:exact-path-local}
    \log\Lambda_{T}^{\mathrm{c}}(u)=u^{\top}\frac{H_{T}^{\theta_{0}}}{\sqrt{T}}-\frac{1}{2}u^{\top}\frac{V_{T}^{\theta_{0}}}{T}u+B_{T}(u),
\end{equation}
where
\begin{equation}\label{eq:BT}
    B_{T}(u)=\frac{\rho_{u}}{\sigma T}\int_{0}^{T}X_{s}^{-\gamma}\dd W_{s}^{\theta_{0}}-\frac{\rho_{u}}{\sigma^{2}T^{3/2}}\int_{0}^{T}d_{u}(X_{s})X_{s}^{-2\gamma}\dd s-\frac{\rho_{u}^{2}}{2\sigma^{2}T^{2}}\int_{0}^{T}X_{s}^{-2\gamma}\dd s.
\end{equation}
For each $R<\infty$, choose $T_{R}$ sufficiently large that $\theta_{T}(u)\in\Theta$ whenever $T\geq T_{R}$ and $\|u\|\leq R$.
\begin{lemma}[Uniformly negligible joint-parameter remainder]\label{lem:BT-small}
For every $R<\infty$,
\[
    \E_{0}\big[\sup_{\|u\|\leq R}|B_{T}(u)|\big]\leq C_{R}(T^{-1/2}+T^{-1}),\qquad T\geq T_{R}.
\]
\end{lemma}
\begin{proof}
On $\|u\|\leq R$, $|\rho_{u}|\leq C_{R}$ and $|d_{u}(x)|\leq C_{R}(1+x)$. By It{\^o}'s isometry and \eqref{eq:uniform-moments}, the first integral in \eqref{eq:BT} has expected absolute value at most $(\int_{0}^{T}\E_{0}[X_{s}^{-2\gamma}]ds)^{1/2}\leq C\sqrt{T}$, and the second and third at most $C_{R}\int_{0}^{T}\E_{0}[X_{s}^{-2\gamma}+X_{s}^{1-2\gamma}]ds\leq C_{R}T$. With their normalizations, the three terms contribute $C_{R}T^{-1/2}$, $C_{R}T^{-1/2}$ and $C_{R}T^{-1}$.
\end{proof}

By \eqref{eq:exact-path-local}, \eqref{eq:bracket-ergodic} and Lemma~\ref{lem:BT-small},
\[
    \log\Lambda_{T}^{\mathrm{c}}(u)=u^{\top}\frac{H_{T}^{\theta_{0}}}{\sqrt{T}}-\frac{1}{2}u^{\top}I_{0}u+o_{P_{0}}(1),
\]
with a remainder that is uniform over compact sets of local directions; together with \eqref{eq:continuous-score-clt}, this is LAN of the continuous-path experiment. It says nothing yet about the exact sampled likelihood.

\subsection{Restriction to a grid and conditional transfer}
Recall that $\mathbf{X}_{n}=(X_{t_{0}},\ldots,X_{t_{n}})$ and $\cG_{n}=\sigma(\mathbf{X}_{n})$. The likelihood ratio of the discrete experiment satisfies the exact identity
\begin{equation}\label{eq:restricted-likelihood}
    \Lambda_{n}^{\mathrm{d}}(u):=\frac{\dd P_{\theta_{T_{n}}(u)}^{\mathrm{d},n}}{\dd P_{\theta_{0}}^{\mathrm{d},n}}(\mathbf{X}_{n})=\E_{0}\big[\Lambda_{T_{n}}^{\mathrm{c}}(u)\mid\cG_{n}\big].
\end{equation}
Indeed, $\E_{0}[\mathds{1}_{\{\mathbf{X}_{n}\in B\}}\Lambda^{\mathrm{c}}_{T_{n}}(u)]=P^{d,n}_{\theta_{T_{n}}(u)}(B)$ for every Borel set $B$ of the observation space. Consequently, $\Lambda^{\mathrm{d}}_{n}(u)$ is strictly positive almost surely, has mean one, and is the product of the exact transition-density ratios.

The passage from the continuous to the sampled experiment is an instance of the preservation of LAN under information loss studied by \citet{LeCamYang1988}. Since $\log\E_{0}[\Lambda^{\mathrm{c}}_{T_{n}}(u)\mid\cG_{n}]\neq\E_{0}[\log\Lambda^{\mathrm{c}}_{T_{n}}(u)\mid\cG_{n}]$ in general, we use the following conditional-likelihood form of this principle.

\begin{lemma}[Conditional likelihood transfer]\label{lem:conditional-transfer}
Let $(\Lambda_{n})>0$ be integrable random variables forming a uniformly integrable family under $P_{0}$, and let $(\cG_{n})$ be sub-sigma-fields. Suppose that $A_{n}$ are real, $\cG_{n}$-measurable random variables satisfying
\[
    A_{n}=O_{P_{0}}(1),\qquad \log\Lambda_{n}-A_{n}=o_{P_{0}}(1).
\]
Then
\begin{equation}\label{eq:transfer-conclusion}
    \log\E_{0}[\Lambda_{n}\mid\cG_{n}]-A_{n}=o_{P_{0}}(1).
\end{equation}
\end{lemma}
\begin{proof}
Set $D_{n}=\log\Lambda_{n}-A_{n}$ and, for $M>0$, $B_{n,M}=\{|A_{n}|\leq M\}\in\cG_{n}$. On $B_{n,M}$,
\[
    |\Lambda_{n}-e^{A_{n}}|=e^{A_{n}}|e^{D_{n}}-1|\leq e^{M}|e^{D_{n}}-1|.
\]
Thus $Y_{n,M}=\mathds{1}_{B_{n,M}}(\Lambda_{n}-e^{A_{n}})\to0$ in probability. As $|Y_{n,M}|\leq\Lambda_{n}+e^{M}$, it is uniformly integrable for fixed $M$, so $\E_{0}[|Y_{n,M}|]\to0$. Put $C_{n}=\E_{0}[\Lambda_{n}\mid\cG_{n}]$. Conditional $L^{1}$ contraction gives
\[
    \E_{0}\big[\mathds{1}_{B_{n,M}}|C_{n}-e^{A_{n}}|\big]\leq\E_{0}\big[|Y_{n,M}|\big]\longrightarrow 0.
\]
For any $\varepsilon>0$,
\[
    P_{0}\big(|C_{n}e^{-A_{n}}-1|>\varepsilon\big)\leq P_{0}\big(|A_{n}|>M\big)+\frac{e^{M}}{\varepsilon}\E_{0}\big[\mathds{1}_{B_{n,M}}|C_{n}-e^{A_{n}}|\big].
\]
First let $n\to\infty$ at fixed $M$, then let $M\to\infty$ using $A_{n}=O_{P_{0}}(1)$. We get $C_{n}e^{-A_{n}}\to1$ in probability. The ratio is almost surely strictly positive and finite, so continuity of the logarithm at one proves \eqref{eq:transfer-conclusion}.
\end{proof}

The lemma requires uniform integrability of the likelihood ratios, rather than merely their mean-one normalization; we verify it next.

\begin{lemma}[Uniform integrability along local sequences]\label{lem:path-LR-UI}
If $T_{n}\to\infty$ and $u_{n}\to u$ deterministically, then the genuine path likelihood ratios $\Lambda_{T_{n}}^{\mathrm{c}}(u_{n})$ form a uniformly integrable family under $P_{0}$.
\end{lemma}

\begin{proof}
By \eqref{eq:exact-path-local}, the boundedness of $(u_{n})$, Lemma~\ref{lem:BT-small}, \eqref{eq:continuous-score-clt}, and \eqref{eq:bracket-ergodic},
\[
    \Lambda_{T_{n}}^{\mathrm{c}}(u_{n})\Longrightarrow\Lambda_{\infty}=\exp\{u^{\top}Z-\frac{1}{2}u^{\top}I_{0}u\}, \qquad Z\sim\mathcal{N}_{2}(0,I_{0}).
\]
Every finite-horizon ratio has expectation one by Lemma~\ref{lem:path-equivalence}; the Gaussian moment-generating function likewise gives $\E[\Lambda_{\infty}]=1$. For completeness, let $K>0$. Since $x\mapsto x\wedge K$ is bounded and continuous, $\E_{0}[\Lambda_{T_{n}}^{\mathrm{c}}(u_{n})\wedge K]\to\E[\Lambda_{\infty}\wedge K]$. Using $\E_{0}[\Lambda_{T_{n}}^{\mathrm{c}}(u_{n})]=\E[\Lambda_{\infty}]=1$ gives $\E_{0}[(\Lambda_{T_{n}}^{\mathrm{c}}(u_{n})-K)^{+}]\to\E[(\Lambda_{\infty}-K)^{+}]$. The right side tends to zero as $K\to\infty$ by dominated convergence. Since $x\mathds{1}_{\{x>2K\}}\leq 2(x-K)^{+}$ for $x\geq 0$, the usual tail criterion proves asymptotic uniform integrability. Finitely many initial terms do not affect the conclusion.
\end{proof}

\subsection{Proof of the main LAN theorem}
\begin{proof}[Proof of Theorem~\ref{thm:main-lan}]
By Proposition~\ref{prop:joint-score-clt}, $Z_{n}=\Ud(\theta_{0})/\sqrt{T_{n}}\Rightarrow\mathcal{N}_{2}(0,I_{0})$, and $I_{0}\succ0$ by Lemma~\ref{lem:information-positive}. It remains to establish the likelihood ratio expansion.

Let $u_{n}\to u$ be a deterministic sequence and choose $R$ such that $\|u_{n}\|\leq R$ eventually. Define the observable quadratic center
\begin{equation}\label{eq:observable-center}
    A_{n}(u_{n})=u_{n}^{\top}Z_{n}-\frac{1}{2}u_{n}^{\top}I_{0}u_{n}.
\end{equation}
It is $\cG_{n}$-measurable and $O_{P_{0}}(1)$ by the score CLT. The exact path expansion \eqref{eq:exact-path-local} gives
\[
    \log\Lambda_{T_{n}}^{\mathrm{c}}(u_{n})-A_{n}(u_{n})=u_{n}^{\top}\frac{\Hd-\Ud(\theta_{0})}{\sqrt{T_{n}}}-\frac{1}{2}u_{n}^{\top}\Big(\frac{V_{T_{n}}^{\theta_{0}}}{T_{n}}-I_{0}\Big)u_{n}+B_{T_{n}}(u_{n}).
\]
By Proposition~\ref{prop:primitive-recovery}, Lemma~\ref{lem:bracket-UI} and Lemma~\ref{lem:BT-small}, the three terms on the right tend to zero in $L^{1}(P_{0})$; for the first, $\E_{0}[|u_{n}^{\top}(\Hd-\Ud(\theta_{0}))/\sqrt{T_{n}}|]\leq C_{R}\Delta_{n}$. Hence
\begin{equation}\label{eq:observable-path-approx}
    \log\Lambda_{T_{n}}^{\mathrm{c}}(u_{n})-A_{n}(u_{n})=o_{P_{0}}(1).
\end{equation}
By Lemma~\ref{lem:path-LR-UI}, Lemma~\ref{lem:conditional-transfer} applies with $\Lambda_{n}=\Lambda^{\mathrm{c}}_{T_{n}}(u_{n})$, $A_{n}=A_{n}(u_{n})$ and $\cG_{n}$, and \eqref{eq:restricted-likelihood} yields $\log\Lambda^{\mathrm{d}}_{n}(u_{n})-A_{n}(u_{n})=o_{P_{0}}(1)$. Substituting \eqref{eq:observable-center} proves the sequential expansion in Theorem~\ref{thm:main-lan}; taking $u_{n}\equiv u$ gives \eqref{eq:main-lan}.
\end{proof}

\section{Proof of uniform LAN}\label{sec:ulan}
This section proves Theorem~\ref{thm:ulan}. The notation is that of Subsection~\ref{subsec:ulan}.

\subsection{A uniform ergodic theorem}
The only ingredient of Sections~\ref{sec:recovery}--\ref{sec:lanproof} that is not already uniform in the parameter is the ergodic theorem \eqref{eq:ergodic-powers}. We replace it by a quantitative version with constants that are uniform on compact sets. Since every compact subset of $\Theta$ is contained in a rectangle, we may and do assume that $K=[\mu_{-},\mu_{+}]\times[\kappa_{-},\kappa_{+}]\subset(0,\infty)^{2}$.

With $\lambda_{\theta,0}$ and $\lambda_{\theta,\infty}$ as in Appendix~\ref{moments}, put
\[
    \psi_{\theta}(x)=\lambda_{\theta,0}x^{-(2\gamma-1)}+\lambda_{\theta,\infty}x^{2-2\gamma}, \qquad x>0.
\]
By \eqref{eq:appendix-speed}, $\pi_{\theta}(dx)\propto x^{-2\gamma}e^{-\psi_{\theta}(x)}dx$, and $\psi_{\theta}'(x)=-2b_{\theta}(x)/\xi^{2}(x)$. On $K$, both $\lambda_{\theta,0}$ and $\lambda_{\theta,\infty}$ are bounded above and below by positive constants.

\begin{lemma}[Laplace-type bounds]\label{lem:laplace}
Let $r\in\R$, $x_{K}=\min\{1,\mu_{-}/2\}$ and $X_{K}=\max\{1,2\mu_{+}\}$. There is $C=C_{K,r}$ such that, for all $\theta\in K$,
\begin{align}
    \int_{0}^{x}y^{r}e^{-\psi_{\theta}(y)}dy&\leq Cx^{r+2\gamma}e^{-\psi_{\theta}(x)}, \qquad 0<x\leq x_{K},\label{eq:lap0}\\
    \int_{x}^{\infty}y^{r}e^{-\psi_{\theta}(y)}dy&\leq Cx^{r+2\gamma-1}e^{-\psi_{\theta}(x)},
\qquad x\geq X_{K}.\label{eq:lapinf}
\end{align}
\end{lemma}

\begin{proof}
Put $e_{\theta}=e^{-\psi_{\theta}}$, so that $e_{\theta}'=2b_{\theta}\xi^{-2}e_{\theta}$. 

For $0<y\leq x_{K}$ we have $\mu-y\geq\mu_{-}/2$, hence $2b_{\theta}(y)/\xi(y)^{2}\geq cy^{-2\gamma}$ with $c=\kappa_{-}\mu_{-}/\sigma^{2}$, and $y^{r}e_{\theta}(y)\leq c^{-1}y^ae_{\theta}'(y)$ with $a=r+2\gamma$. If $a\geq 0$, then for $x\leq x_{K}$, $\int_{0}^{x}y^{r}e_{\theta}dy\leq c^{-1}x^{a}\int_{0}^{x}e_{\theta}'dy=c^{-1}x^{a}e_{\theta}(x)$, because $e_{\theta}(0+)=0$. If $a<0$, the boundary term $y^{a}e_{\theta}(y)$ vanishes as $y\downarrow0$, since $\psi_{\theta}(y)\geq\lambda_{\theta,0}y^{-(2\gamma-1)}$ with $\inf_{K}\lambda_{\theta,0}>0$. Integration by parts gives $\int_{0}^{x}y^{a}e_{\theta}'dy=x^{a}e_{\theta}(x)+|a|\int_{0}^{x}y^{a-1}e_{\theta}dy$. The last integral has the form of the left side of \eqref{eq:lap0} with $r$ replaced by $r+(2\gamma-1)>r$. After finitely many steps, whose number depends only on $r$ and $\gamma$, the exponent becomes nonnegative. Since $x\leq 1$, every power of $x$ produced along the way is at most $x^{r+2\gamma}$. This proves \eqref{eq:lap0}.

For $y\geq X_{K}$ we have $y-\mu\geq y/2$, hence $-2b_{\theta}(y)/\xi(y)^{2}\geq c'y^{1-2\gamma}$ with $c'=\kappa_{-}/\sigma^{2}$, and so $y^{r}e_{\theta}(y)\leq c'^{-1}y^{r+2\gamma-1}(-e_{\theta}'(y))$. If $a'=r+2\gamma-1\leq 0$, the bound \eqref{eq:lapinf} follows directly. If $a'>0$, integration by parts gives $\int_{x}^{\infty}y^{a'}(-e_{\theta}')dy=x^{a'}e_{\theta}(x)+a'\int_{x}^{\infty}y^{a'-1}e_{\theta}dy$, because $e_{\theta}(y)\leq e^{-\lambda_{\theta,\infty}y^{2-2\gamma}}$ makes the boundary term at infinity vanish. The last integral has the form of the left side of \eqref{eq:lapinf} with $r$ replaced by $r-(2-2\gamma)<r$. Iterating, and using $x\geq 1$, proves \eqref{eq:lapinf}.
\end{proof}

\begin{lemma}[Uniform ergodic theorem]\label{lem:uerg}
Let $p\in\R$.
\begin{enumerate}
    \item[(i)] The map $\theta\mapsto\pi_{\theta}(x^{p})$ is continuous on $\Theta$.
    \item[(ii)] There is $C=C_{K,p}$ such that, for all $T\geq 1$,
    \[
        \sup_{\theta\in K}\E_{\theta}\Big[\Big|\frac1T\int_{0}^{T}X_{s}^{p}ds-\pi_{\theta}(x^{p})\Big|^{2}\Big]\leq\frac{C}{T}.
    \]
    \item[(iii)] For $\Delta_{n}\leq 1$ and $T_{n}\geq 1$,
    \[
        \sup_{\theta\in K}\E_{\theta}\Big[\Big|\frac{1}{n}\sum_{i=1}^{n}X_{t_{i-1}}^{p}-\pi_{\theta}(x^{p})\Big|\Big]\leq C\big(\Delta_{n}^{1/2}+T_{n}^{-1/2}\big).
    \]
\end{enumerate}
\end{lemma}

\begin{proof}
\leavevmode

(i) Let $K'\subset\Theta$ be a compact rectangle. For $\theta\in K'$, the function $x^{p-2\gamma}e^{-\psi_{\theta}(x)}$ is continuous in $\theta$ and bounded by $x^{p-2\gamma}\exp\{-\underline\lambda_{0}x^{-(2\gamma-1)}-\underline\lambda_{\infty}x^{2-2\gamma}\}$, where $\underline\lambda_{0}=\inf_{K'}\lambda_{\theta,0}>0$ and $\underline\lambda_{\infty}=\inf_{K'}\lambda_{\theta,\infty}>0$. This bound is integrable on $(0,\infty)$. Dominated convergence, applied to the numerator and to the normalizing constant ($p=0$), proves continuity.

(ii) Let $h_{\theta}(x)=x^{p}-\pi_{\theta}(x^{p})$ and define
\[
    \varphi_{\theta}'(x)=\frac2{\sigma^{2}}e^{\psi_{\theta}(x)}\int_{0}^{x}y^{-2\gamma}h_{\theta}(y)e^{-\psi_{\theta}(y)}dy, \qquad \varphi_{\theta}(x)=\int_{1}^{x}\varphi_{\theta}'(z)dz.
\]
Since $\pi_{\theta}(h_{\theta})=0$, also
$\varphi_{\theta}'(x)=-\frac2{\sigma^{2}}e^{\psi_{\theta}(x)}\int_{x}^{\infty}y^{-2\gamma}h_{\theta}(y)e^{-\psi_{\theta}(y)}dy$. Using $\psi_{\theta}'=-2b_{\theta}/\xi^{2}$, we get
\[
    \frac{\sigma^{2}}{2}\frac{d}{dx}\big(e^{-\psi_{\theta}}\varphi_{\theta}'\big)=x^{-2\gamma}e^{-\psi_{\theta}}\Big(\frac{1}{2}\sigma^{2}x^{2\gamma}\varphi_{\theta}''+b_{\theta}\varphi_{\theta}'\Big),
\]
so that $\mathcal{L}_{\theta}\varphi_{\theta}=h_{\theta}$ on $(0,\infty)$, and
$\varphi_{\theta}\in C^{2}(0,\infty)$.

We bound $\varphi_{\theta}'$ uniformly on $K$. By part~(i), $M=\sup_K|\pi_{\theta}(x^{p})|<\infty$. On $(0,x_{K}]$, the first formula and \eqref{eq:lap0} with $r=p-2\gamma$ and $r=-2\gamma$ give $|\varphi_{\theta}'(x)|\leq C(x^{p}+1)$. On $[X_{K},\infty)$, the second formula and \eqref{eq:lapinf} give $|\varphi_{\theta}'(x)|\leq C(x^{p-1}+x^{-1})$. On $[x_{K},X_{K}]$, the factor $e^{\psi_{\theta}}$ is bounded uniformly on $K$, and $\int_{0}^{\infty}y^{-2\gamma}|h_{\theta}(y)|e^{-\psi_{\theta}(y)}dy$ is bounded by part~(i).

Integrating, we obtain $q=q(p)\geq 1$ and $C=C_{K,p}$ with
\begin{equation}\label{eq:poissonbd}
    |\varphi_{\theta}(x)|+|\varphi_{\theta}'(x)\xi(x)|\leq C(x^q+x^{-q}), \qquad x>0,~\theta\in K.
\end{equation}
The localized It{\^o} formula, with the localization removed as in the proof of Proposition~\ref{prop:primitive-recovery} by means of Lemma~\ref{lem:longtime-moments} and \eqref{eq:poissonbd}, gives, under $P_{\theta}$,
\[
    \varphi_{\theta}(X_{T})-\varphi_{\theta}(x_{0})=\int_{0}^{T}h_{\theta}(X_{s})ds+\int_{0}^{T}\varphi_{\theta}'\xi(X_{s})dW^{\theta}_{s}.
\]
Hence, by It{\^o}'s isometry, \eqref{eq:poissonbd} and Lemma~\ref{lem:longtime-moments},
\[
    \E_{\theta}\Big[\Big|\int_{0}^{T}h_{\theta}(X_{s})ds\Big|^{2}\Big]\leq 3\E_{\theta}[\varphi_{\theta}(X_{T})^{2}]+3\varphi_{\theta}(x_{0})^{2}+3\int_{0}^{T}\E_{\theta}\big[(\varphi_{\theta}'\xi)^{2}(X_{s})\big]ds\leq C(1+T),
\]
uniformly in $\theta\in K$. Divide by $T^{2}$.

(iii) By the localized It{\^o} formula, as in the proof of Proposition~\ref{prop:primitive-recovery} and Lemma~\ref{lem:longtime-moments}, $\E_{\theta}[|X_{s}^{p}-X_{r}^{p}|]\leq C(s-r)^{1/2}$ for $0\leq s-r\leq 1$, uniformly in $\theta\in K$. Hence the grid average and the time average differ by at most $C\Delta_{n}^{1/2}$ in $L^{1}(P_{\theta})$. Combine this with (ii) and the Cauchy--Schwarz inequality.
\end{proof}

\subsection{Proof of Theorem~\ref{thm:ulan}}

\begin{lemma}[Uniform constants]\label{lem:uconst}
Let $\Delta_{n}\leq 1$.
\begin{enumerate}
    \item[(i)] $\sup_{\theta\in K}\E_{\theta}\big[\|H^{\theta}_{T_{n}}-U^{\mathrm{d}}_{n}(\theta)\|^{2}\big]\leq C_{K}T_{n}\Delta_{n}^{2}$.
    \item[(ii)] For $R<\infty$ there is $T_{K,R}$ such that $\theta+u/\sqrt{T}\in\Theta$ whenever $\theta\in K$, $\|u\|\leq R$ and
    $T\geq T_{K,R}$. Moreover, for $T\geq T_{K,R}$,
    \[
        \sup_{\theta\in K}\E_{\theta}\big[\sup_{\|u\|\leq R}|B_{T}(\theta;u)|\big]\leq C_{K,R}\big(T^{-1/2}+T^{-1}\big),
    \]
where $B_{T}(\theta;u)$ is defined by \eqref{eq:BT} with $\theta_{0}$ replaced by $\theta$.
\end{enumerate}
\end{lemma}

\begin{proof}
\leavevmode

(i) Repeat the proof of Proposition~\ref{prop:primitive-recovery} at $\theta\in K$. The functions $F_{\theta}$ (the primitive in \eqref{eq:segment-functional}), $A_{\theta}=\mathcal{L}_{\theta}F_{\theta}$, $\mathcal{L}_{\theta}A_{\theta}$ and $A_{\theta}'\xi$ are finite linear combinations of real powers, with coefficients that are continuous in $\theta$. Lemma~\ref{lem:longtime-moments} therefore gives \eqref{eq:primitive-moments}, and hence \eqref{eq:primitive-increment}, uniformly in $\theta\in K$. The remaining steps are exact identities (It{\^o}'s formula, semigroup centering, conditional projection) or use only \eqref{eq:primitive-moments} and \eqref{eq:primitive-increment}.

(ii) The first claim holds because $K$ has positive distance from $\partial\Theta$. The second follows from the proof of Lemma~\ref{lem:BT-small}, which uses only It{\^o}'s isometry and \eqref{eq:uniform-moments}.
\end{proof}

\begin{proof}[Proof of Theorem~\ref{thm:ulan}]
\leavevmode

\emph{Continuity and positivity of $I$.} Write
$\theta=(\mu,\kappa)^{\top}$. Since $g_{\theta}=\xi^{-1}(\kappa,\mu-x)^{\top}$, the entries of $\sigma^{2}I(\theta)$ are
\[
    \kappa^{2}\pi_{\theta}(x^{-2\gamma}), \quad \kappa\big(\mu\pi_{\theta}(x^{-2\gamma})-\pi_{\theta}(x^{1-2\gamma})\big), \quad \mu^{2}\pi_{\theta}(x^{-2\gamma})-2\mu\pi_{\theta}(x^{1-2\gamma})+\pi_{\theta}(x^{2-2\gamma}),
\]
which are continuous by Lemma~\ref{lem:uerg}(i). Positive definiteness follows as in Lemma~\ref{lem:information-positive}.

Fix $\theta_{n}\to\theta_{*}$ in $K$ and $u_{n}\to u$ with $\|u_{n}\|\leq R$, and write $P_{n}=P_{\theta_{n}}$ and $\E_{n}=\E_{\theta_{n}}$.

\emph{Step~1: bracket.} The entries of $V^{\theta_{n}}_{T_{n}}/T_{n}$ are the expressions above, with $\pi_{\theta}(x^{p})$ replaced by $T_{n}^{-1}\int_{0}^{T_{n}}X_{s}^{p}ds$ and $\theta$ replaced by $\theta_{n}$, for $p\in\{-2\gamma,1-2\gamma,2-2\gamma\}$. By Lemma~\ref{lem:uerg}(ii) and (i),
\[
    \E_{n}\big[\|V^{\theta_{n}}_{T_{n}}/T_{n}-I(\theta_{*})\|\big]\longrightarrow 0.
\]

\emph{Step~2: path-score CLT.} Fix $z\in\R^{2}$. Then $M^{n}_{t}=z^{\top}H^{\theta_{n}}_{t}/\sqrt{T_{n}}$, $t\leq T_{n}$, is a continuous $P_{n}$-martingale with $\langle M^{n}\rangle_{T_{n}}=z^{\top}V^{\theta_{n}}_{T_{n}}z/T_{n}\to z^{\top}I(\theta_{*})z$ in $P_{n}$-probability. By the Dambis--Dubins--Schwarz theorem \citep[Chapter~V]{RY99}, on an enlarged probability space $M^{n}_{T_{n}}=\bar{W}^{n}(\langle M^{n}\rangle_{T_{n}})$ for a standard Brownian motion $\bar{W}^{n}$. The law of $\bar{W}^{n}$ does not depend on $n$, and Brownian paths are continuous, so $\bar{W}^{n}(\langle M^{n}\rangle_{T_{n}})-\bar{W}^{n}(z^{\top}I(\theta_{*})z)\to0$ in probability. Hence $M^{n}_{T_{n}}\Rightarrow N(0,z^{\top}I(\theta_{*})z)$, and the Cram{\'e}r--Wold device gives $H^{\theta_{n}}_{T_{n}}/\sqrt{T_{n}}\Rightarrow \mathcal{N}_{2}(0,I(\theta_{*}))$ under $P_{n}$.

\emph{Step~3: part (i).} By Lemma~\ref{lem:uconst}(i), $\|Z_{n}(\theta_{n})-H^{\theta_{n}}_{T_{n}}/\sqrt{T_{n}}\|_{L^{2}(P_{n})}\leq C_{K}\Delta_{n}$, which tends to zero. Together with Step~2, this proves (i).

\emph{Step~4: path expansion.} The identity \eqref{eq:exact-path-local} holds at every base point. At $\theta_{n}$ it reads
\[
    \log\Lambda^{\mathrm{c}}_{T_{n}}(\theta_{n};u_{n})=u_{n}^{\top}\frac{H^{\theta_{n}}_{T_{n}}}{\sqrt{T_{n}}}-\frac{1}{2}u_{n}^{\top}\frac{V^{\theta_{n}}_{T_{n}}}{T_{n}}u_{n}+B_{T_{n}}(\theta_{n};u_{n}),
\]
where $\Lambda^{\mathrm{c}}_{T}(\theta;u)$ is the path likelihood ratio of $\theta+u/\sqrt{T}$ relative to $\theta$. Put $A_{n}=u_{n}^{\top}Z_{n}(\theta_{n})-\frac{1}{2}u_{n}^{\top}I(\theta_{n})u_{n}$, which is $\cG_{n}$-measurable and $O_{P_{n}}(1)$ by Step~3. By Steps~1 and~3, the continuity of $I$, and Lemma~\ref{lem:uconst}(ii),
\[
    \log\Lambda^{\mathrm{c}}_{T_{n}}(\theta_{n};u_{n})-A_{n}\longrightarrow 0 \qquad \text{in }L^{1}(P_{n}).
\]

\emph{Step~5: uniform integrability.} By Steps~2--4, under $P_{n}$,
\[
    \log\Lambda^{\mathrm{c}}_{T_{n}}(\theta_{n};u_{n})\Longrightarrow\mathcal{N}\Big(-\frac{1}{2}u^{\top}I(\theta_{*})u,~u^{\top}I(\theta_{*})u\Big),
\]
and $\E_{n}[\Lambda^{\mathrm{c}}_{T_{n}}(\theta_{n};u_{n})]=1$ by Lemma~\ref{lem:path-equivalence}. The argument of Lemma~6.3 then shows that $\Lambda^{\mathrm{c}}_{T_{n}}(\theta_{n};u_{n})$ is uniformly integrable along $(P_{n})$.

\emph{Step~6: transfer.} The restriction identity \eqref{eq:restricted-likelihood} holds at every base point: $\Lambda^{\mathrm{d}}_{n}(\theta_{n};u_{n})=\E_{n}[\Lambda^{\mathrm{c}}_{T_{n}}(\theta_{n};u_{n})\mid\cG_{n}]$. The proof of Lemma~\ref{lem:conditional-transfer} uses, for each $n$, only the single probability measure under which the $n$th variables are considered. It therefore applies verbatim with $P_{0}$ replaced by $P_{n}$. By Steps~4 and~5, $\log\Lambda^{\mathrm{d}}_{n}(\theta_{n};u_{n})-A_{n}=o_{P_{n}}(1)$, which is (ii).
\end{proof}

\section{Attainment of the LAN bound by an explicit estimator}\label{sec:explicit}
Since the exact transition density of \eqref{eq:intro-model} is not available in closed form, neither is the exact discrete score $\Ud(\theta)$, and the usual one-step construction from a preliminary estimator does not yield an explicit estimator. Because the drift of \eqref{eq:intro-model} is affine, however, the conditional mean of $X_{t_{i}}$ given $X_{t_{i-1}}$ is explicit for every $\gamma$. In this section we show that the weighted least-squares estimator built on this conditional mean provides an observable central sequence and attains the LAN bound in the full sampling regime of Theorem~\ref{thm:main-lan}, from the fixed initial state $x_{0}$. We also quantify what is lost by using only the conditional mean: at finite $\Delta_{n}$, its estimating function falls short of the exact discrete information by an amount of order $\Delta_{n}$ per unit time, whereas the exact discrete likelihood falls short of the continuous-path information only by $O(\Delta_{n}^{2})$ per unit time (Theorem~\ref{thm:main-recovery}).

\subsection{The estimator}\label{subsec:estimator}
For $\theta=(\mu,\kappa)^{\top}\in\Theta$ and $\Delta>0$ put
\[
    \alpha_{\theta}(\Delta)=\mu\big(1-e^{-\kappa\Delta}\big), \qquad \beta_{\theta}(\Delta)=e^{-\kappa\Delta}.
\]
Lemma~\ref{lem:residual} below shows that $\E_{\theta}[X_{t+\Delta}\mid X_{t}=x]=\alpha_{\theta}(\Delta)+\beta_{\theta}(\Delta)x$ for all $x>0$. Let
\[
    w(x)=x^{-2\gamma},\qquad v(x)=(1,x)^{\top} ,\qquad x>0 .
\]
The weight $w$ does not depend on the unknown parameter. Minimizing $\sum_{i=1}^{n}w(X_{t_{i-1}})(X_{t_{i}}-\alpha-\beta X_{t_{i-1}})^{2}$ over $(\alpha,\beta)\in\R^{2}$ gives
\begin{equation}\label{eq:wls}
\widehat{\beta}_{n}=\frac{S_{0}S_{11}-S_{1}S_{01}}{S_{0}S_{2}-S_{1}^{2}},\qquad
\widehat{\alpha}_{n}=\frac{S_{01}-\widehat{\beta}_{n}S_{1}}{S_{0}},
\end{equation}
where
\[
    S_{k}=\sum_{i=1}^{n}w(X_{t_{i-1}})X_{t_{i-1}}^{k}~(k=0,1,2), \quad  S_{01}=\sum_{i=1}^{n}w(X_{t_{i-1}})X_{t_{i}}, \quad S_{11}=\sum_{i=1}^{n}w(X_{t_{i-1}})X_{t_{i-1}}X_{t_{i}}.
\]
For $n\geq 2$ the denominator $S_{0}S_{2}-S_{1}^{2}$ is almost surely positive by the strict Cauchy--Schwarz inequality, because $X_{t_{1}}\neq x_{0}$ almost surely (Lemma~\ref{lem:finite-regularity}). On the event $\mathcal{E}_{n}=\{\widehat{\alpha}_{n}>0,~0<\widehat{\beta}_{n}<1\}$ define
\begin{equation}\label{eq:thetahat}
    \widehat{\mu}_{n}=\frac{\widehat{\alpha}_{n}}{1-\widehat{\beta}_{n}},\qquad
\widehat{\kappa}_{n}=-\frac{\log\widehat{\beta}_{n}}{\Delta_{n}},
\end{equation}
and put $\widehat{\theta}_{n}=(\widehat{\mu}_{n},\widehat{\kappa}_{n})^{\top}$; off $\mathcal{E}_{n}$ let $\widehat{\theta}_{n}=\theta^{\dagger}$ for an arbitrary fixed $\theta^{\dagger}\in\Theta$. The estimator is in closed form. It does not involve $\sigma$, and it uses $\gamma$ only through the weight $w$.

\begin{remark}[Relation to martingale estimating functions]\label{rem:attribution}
The pair $(\widehat{\alpha}_{n},\widehat{\beta}_{n})$ is the weighted least-squares estimator of \citet[(2.18)]{BS95}, and its weight satisfies the small-$\Delta$ optimality condition of \citet[Theorem~2.2(i)]{Jac02}. Indeed, with
\[
    D_{\theta}=
    \begin{pmatrix}
        \kappa & 0\\ 
        \mu&-1
    \end{pmatrix},
    \qquad D_{\theta}v(x)=(\kappa,\mu-x)^{\top}=\partial_{\theta} b_{\theta}(x),
\]
at $(\alpha,\beta)=(\alpha_{\theta}(\Delta_{n}),\beta_{\theta}(\Delta_{n}))$ the normal equations of \eqref{eq:wls} are equivalent to
\[
    \sum_{i=1}^{n}c_{\theta}(X_{t_{i-1}})\big[X_{t_{i}}-\alpha_{\theta}(\Delta_{n})-\beta_{\theta}(\Delta_{n})X_{t_{i-1}}\big]=0,
\]
because $c_{\theta}=\xi^{-2}\partial_{\theta}b_{\theta}=\sigma^{-2}wD_{\theta}v$ and $D_{\theta}$ is nonsingular. Since $\theta\mapsto(\alpha_{\theta}(\Delta),\beta_{\theta}(\Delta))$ maps $\Theta$ bijectively onto $(0,\infty)\times(0,1)$, on $\mathcal{E}_{n}$ the estimator $\widehat{\theta}_{n}$ is the zero of this estimating function. Because the flow of $\dot{x}=\kappa(\mu-x)$ over a time $\Delta$ maps $x$ to $\alpha_{\theta}(\Delta)+\beta_{\theta}(\Delta)x$, the same construction with $w\equiv1$ yields, on $E_{n}$, the trajectory-fitting estimator of \citet{Masuda2005}, and with $1-\widehat{\beta}_{n}$ in place of $-\log\widehat{\beta}_{n}$ it yields his least-squares estimator. The weight $w$ is what makes $\widehat{\theta}_{n}$ efficient; Section~\ref{subsec:numerics} quantifies the loss for $w\equiv1$. 

The estimating function is an exact martingale, because it uses the exact conditional mean; this is why no condition coupling $T_{n}$ and $\Delta_{n}$ is needed for Proposition~\ref{prop:explicit}. Estimators that approximate the conditional mean, by an Euler step or, for nonlinear drifts, by the deterministic flow, carry a bias, which is controlled by such a condition: the asymptotic normality results of \citet{MazzonettoNieto2025} and, for diffusion-type noise, of \citet{Masuda2005} are established under $T_{n}\Delta_{n}\to0$. For (1.1), the bias of the Euler estimator is visible in Table~\ref{tab:sim}.

What the classical theory does not provide is the efficiency of this estimator for \eqref{eq:intro-model}. The high-frequency theory of \citet{Sorensen2024} assumes globally Lipschitz coefficients and polynomial growth of the coefficients and of the estimating function. It identifies the efficiency bound through the LAN property of \citet{Gobet2002}, which assumes uniform ellipticity. Global Lipschitz continuity and uniform ellipticity fail here, because $\xi(x)=\sigma x^{\gamma}$ is not Lipschitz and vanishes at zero, and the estimating function is not of polynomial growth, because the weight $w$ is singular there. This is not a purely formal obstacle, because the behaviour of the estimating function near the boundary is governed by negative moments of the process. Already in the square-root case $\gamma=1/2$, the corresponding weight $x^{-1}$ is integrable against the invariant law only if $r=2\kappa_{0}\mu_{0}/\sigma^{2}>1$, and the comparison argument of Lemma~\ref{lem:observable} needs further negative moments. The analysis of \citet{CHM24} for that case is carried out under $r>5$.

In this section, the moment bounds of Lemma~\ref{lem:longtime-moments}, which hold for all positive and negative orders when $\gamma\in(1/2,1)$, replace the Lipschitz and polynomial-growth hypotheses, and Theorem~\ref{thm:main-lan} replaces the LAN property of \citet{Gobet2002}. With these two inputs the proof below is short. Its brevity reflects the strong repulsion of the boundary at zero for $\gamma\in(1/2,1)$; the argument does not carry over verbatim to $\gamma=1/2$ (see Remark~\ref{rem:cir}).
\end{remark}

\subsection{Asymptotic efficiency}
\begin{proposition}[Efficient explicit estimation]\label{prop:explicit}
Assume $\Delta_{n}\to0$ and $T_{n}=n\Delta_{n}\to\infty$. Then $P_{0}(\mathcal{E}_{n})\to1$ and 
\begin{equation}\label{eq:asylin}
    \sqrt{T_{n}}(\widehat{\theta}_{n}-\theta_{0})=I_{0}^{-1}Z_{n}+o_{P_{0}}(1).
\end{equation}
Consequently, for every bounded deterministic sequence $u_{n}\to u$,
\begin{equation}\label{eq:regular}
    \sqrt{T_{n}}\big(\widehat{\theta}_{n}-\theta_{T_{n}}(u_{n})\big)\Longrightarrow\mathcal{N}_{2}(0,I_{0}^{-1})\qquad\text{under }P^{\mathrm{d},n}_{\theta_{T_{n}}(u_{n})} .
\end{equation}
In particular, $\widehat{\theta}_{n}$ is regular, its limit law attains the bound of the convolution theorem, and for every bounded continuous bowl-shaped loss $\ell:\R^{2}\to[0,\infty)$ and every $c>0$,
\[
    \lim_{n\to\infty}\sup_{\|u\|\leq c}\E_{\theta_{T_{n}}(u)}\Big[\ell\big(\sqrt{T_{n}}(\widehat{\theta}_{n}-\theta_{T_{n}}(u))\big)\Big]=\E\big[\ell(Y)\big], \qquad Y\sim N_2(0,I_{0}^{-1}).
\]
Taking $c\to\infty$, this also establishes attainment of the local asymptotic minimax bound \citep[Chapter~8]{vdV98}.
\end{proposition}

\begin{corollary}[Uniform efficiency]\label{cor:uniformeff}
Let $\widehat{\theta}_{n}$ be the estimator \eqref{eq:thetahat}, assume $\Delta_{n}\to0$ and $T_{n}\to\infty$, and let $K\subset\Theta$ be compact. For deterministic $\theta_{n}\in K$ with $\theta_{n}\to\theta_{*}$ (base points, not to be confused with the estimator $\widehat{\theta}_{n}$) and bounded deterministic $u_{n}\to u$,
\begin{equation}\label{eq:uasylin}
    \sqrt{T_{n}}(\widehat{\theta}_{n}-\theta_{n})=I(\theta_{n})^{-1}Z_{n}(\theta_{n})+o_{P_{\theta_{n}}}(1),
\end{equation}
and, under $P_{\theta_{n}+u_{n}/\sqrt{T_{n}}}$,
\begin{equation}\label{eq:uregular}
    \sqrt{T_{n}}\big(\widehat{\theta}_{n}-\theta_{n}-u_{n}/\sqrt{T_{n}}\big)\Longrightarrow\mathcal{N}_{2}\big(0,I(\theta_{*})^{-1}\big).
\end{equation}
Consequently, for every bounded continuous $\ell:\R^{2}\to[0,\infty)$ and every $c>0$,
\[
    \lim_{n\to\infty}\sup_{\theta\in K}\sup_{\|u\|\leq c}\Big|\E_{\theta+u/\sqrt{T_{n}}}\Big[\ell\big(\sqrt{T_{n}}(\widehat{\theta}_{n}-\theta-u/\sqrt{T_{n}})\big)\Big]-\E\big[\ell(Y_{\theta})\big]\Big|=0,
\]
where $Y_{\theta}\sim\mathcal{N}_{2}(0,I(\theta)^{-1})$. In particular, for bowl-shaped $\ell$, $\widehat{\theta}_{n}$ attains the local asymptotic minimax bound uniformly in $\theta\in K$.
\end{corollary}

\subsection{Proofs}
\begin{lemma}[Exact residuals]\label{lem:residual}
Write $\alpha_{0}=\alpha_{\theta_{0}}(\Delta_{n})$ and $\beta_{0}=\beta_{\theta_{0}}(\Delta_{n})$. For $i=1,\dots,n$,
\begin{equation}\label{eq:residual}
    \varepsilon_{i}:=X_{t_{i}}-\alpha_{0}-\beta_{0}X_{t_{i-1}}=\int_{t_{i-1}}^{t_{i}}e^{-\kappa_{0}(t_{i}-s)}\xi(X_{s})dW^{\theta_{0}}_{s} .
\end{equation}
In particular, $\E_{0}[\varepsilon_{i}\mid\cF_{t_{i-1}}]=0$. The same computation under $\theta$ gives $\E_{\theta}[X_{t+\Delta}\mid X_{t}=x]=\alpha_{\theta}(\Delta)+\beta_{\theta}(\Delta)x$.
\end{lemma}

\begin{proof}
By It{\^o}'s product rule, $d(e^{\kappa_{0}t}X_{t})=\kappa_{0}\mu_{0}e^{\kappa_{0}t}dt+e^{\kappa_{0}t}\xi(X_{t})dW^{\theta_{0}}_{t}$. By \eqref{eq:uniform-moments}, $\int_{0}^{T}\E_{0}[\xi^{2}(X_{s})]ds<\infty$ for every $T$, so the stochastic integral is a square-integrable martingale. Integrating over $[t_{i-1},t_{i}]$ and multiplying by $e^{-\kappa_{0}t_{i}}$ yields the result.
\end{proof}

\begin{lemma}[An observable central sequence]\label{lem:observable}
Put
\[
    \Psi_{n}=\sum_{i=1}^{n}c_{0}(X_{t_{i-1}})\varepsilon_{i} .
\]
Then $\Psi_{n}$ is $\cG_{n}$-measurable and, for $\Delta_{n}\leq 1$, 
\begin{equation}\label{eq:PsiH}
    \E_{0}\big[\|\Psi_{n}-\Hd\|^{2}\big]\leq CT_{n}\Delta_{n} .
\end{equation}
Consequently, $\|\Psi_{n}/\sqrt{T_{n}}-Z_{n}\|_{L^{2}(P_{0})}\leq C\Delta_{n}^{1/2}$.
\end{lemma}

\begin{proof}
Measurability is clear from \eqref{eq:residual}. For $s\in(t_{i-1},t_{i}]$ put
\[
    k_{n}(s)=e^{-\kappa_{0}(t_{i}-s)}c_{0}(X_{t_{i-1}})\xi(X_{s}).
\]
Since $c_{0}(X_{t_{i-1}})$ is $\cF_{t_{i-1}}$-measurable and all moments are finite, \eqref{eq:residual} gives $\Psi_{n}=\sum_{i=1}^{n}\int_{t_{i-1}}^{t_{i}}k_{n}(s)dW^{\theta_{0}}_{s}$, while $\Hd=\sum_{i=1}^{n}\int_{t_{i-1}}^{t_{i}}c_{0}(X_{s})\xi(X_{s})dW^{\theta_{0}}_{s}$. By It{\^o}'s isometry,
\[
    \E_{0}\big[\|\Psi_{n}-\Hd\|^{2}\big]=\sum_{i=1}^{n}\int_{t_{i-1}}^{t_{i}}\E_{0}\Big[\xi^{2}(X_{s})\big\|e^{-\kappa_{0}(t_{i}-s)}c_{0}(X_{t_{i-1}})-c_{0}(X_{s})\big\|^{2}\Big]ds .
\]
For $s\in(t_{i-1},t_{i}]$ we have $0\leq 1-e^{-\kappa_{0}(t_{i}-s)}\leq\kappa_{0}\Delta_{n}$, so the integrand is at most
\[
    2\kappa_{0}^{2}\Delta_{n}^{2}\E_{0}\big[\xi^{2}(X_{s})\|c_{0}(X_{t_{i-1}})\|^{2}\big]+2\E_{0}\big[\xi^{2}(X_{s})\|c_{0}(X_{s})-c_{0}(X_{t_{i-1}})\|^{2}\big].
\]
The first term is bounded by $C\Delta_{n}^{2}$ by \eqref{eq:uniform-moments}. Each component of $c_{0}$, $\mathcal{L}_{0}c_{0}$ and $c_{0}'\xi$ is a finite linear combination of real powers. The localized It{\^o} formula, the BDG and Jensen inequalities, and \eqref{eq:uniform-moments} therefore give
\begin{equation}\label{eq:c0incr}
    \E_{0}\big[\|c_{0}(X_{s})-c_{0}(X_{r})\|^{4}\big]\leq C(s-r)^{2},\qquad 0\leq s-r\leq 1.
\end{equation}
By the Cauchy--Schwarz inequality, the second term is bounded by $C(s-t_{i-1})\leq C\Delta_{n}$. Integrating and summing over $i$ proves \eqref{eq:PsiH}. The last assertion follows from \eqref{eq:PsiH} and Proposition~\ref{prop:primitive-recovery}.
\end{proof}

\begin{proof}[Proof of Proposition~\ref{prop:explicit}]
\leavevmode

\emph{Step~1: exact linear algebra.}
Write $\delta_{n}=(\widehat{\alpha}_{n}-\alpha_{0},\widehat{\beta}_{n}-\beta_{0})^{\top}$. By Lemma~\ref{lem:residual}, $X_{t_{i}}=\alpha_{0}+\beta_{0}X_{t_{i-1}}+\varepsilon_{i}$.
Substitute this into the normal equations $\sum_{i}w(X_{t_{i-1}})v(X_{t_{i-1}})\{X_{t_{i}}-\widehat{\alpha}_{n}-\widehat{\beta}_{n}X_{t_{i-1}}\}=0$ and multiply by $\sigma^{-2}$, noting that $\sigma^{-2}w=\xi^{-2}$. With $n=T_{n}/\Delta_{n}$ this gives
\begin{equation}\label{eq:normal}
    \Gamma_{n}\frac{\sqrt{T_{n}}}{\Delta_{n}}\delta_{n}=\frac{N_{n}}{\sqrt{T_{n}}},
\end{equation}
where
\[
    \Gamma_{n}=\frac{1}{n}\sum_{i=1}^{n}\xi^{-2}vv^{\top}(X_{t_{i-1}}), \qquad N_{n}=\sum_{i=1}^{n}\xi^{-2}(X_{t_{i-1}})v(X_{t_{i-1}})\varepsilon_{i} .
\]
Let $D_{0}=D_{\theta_{0}}$. Since $g_{0}=\xi^{-1}D_{0}v$ and $c_{0}=\xi^{-2}D_{0}v$, we have
\begin{equation}\label{eq:IGamma}
    \Psi_{n}=D_{0}N_{n}, \qquad I_{0}=D_{0}\Gamma D_{0}^{\top}, \qquad \Gamma:=\pi_{0}\big(\xi^{-2}vv^{\top}\big).
\end{equation}
Since $I_{0}\succ0$ and $D_{0}$ is nonsingular, $\Gamma\succ0$.

\emph{Step~2: limits.}
The entries of $\xi^{-2}vv^{\top}$ are multiples of $x^{-2\gamma}$, $x^{1-2\gamma}$ and $x^{2-2\gamma}$, so $\Gamma_{n}\to\Gamma$ in $L^{1}(P_{0})$ by Lemma~\ref{lem:uerg}(iii). By Lemma~\ref{lem:observable} and Proposition~\ref{prop:joint-score-clt}, $\Psi_{n}/\sqrt{T_{n}}=Z_{n}+o_{P_{0}}(1)=O_{P_{0}}(1)$. Hence, by \eqref{eq:normal} and \eqref{eq:IGamma},
\begin{equation}\label{eq:deltalim}
    \frac{\sqrt{T_{n}}}{\Delta_{n}}\delta_{n}=\Gamma^{-1}D_{0}^{-1}Z_{n}+o_{P_{0}}(1).
\end{equation}

\emph{Step~3: the event $\mathcal{E}_{n}$.} For small $\Delta_{n}$, $1-\beta_{0}=1-e^{-\kappa_{0}\Delta_{n}}\geq\kappa_{0}\Delta_{n}/2$, and $\alpha_{0}=\mu_{0}(1-\beta_{0})\geq\mu_{0}\kappa_{0}\Delta_{n}/2$, while
\eqref{eq:deltalim} gives $\|\delta_{n}\|=O_{P_{0}}(\Delta_{n}/\sqrt{T_{n}})=o_{P_{0}}(\Delta_{n})$. Thus $P_{0}(\mathcal{E}_{n})\to1$. This is the only place where $T_{n}\to\infty$ enters beyond Step~2.

\emph{Step~4: back to $\theta$.}
On $\mathcal{E}_{n}$, \eqref{eq:thetahat} and $\alpha_{0}/(1-\beta_{0})=\mu_{0}$ give the exact identities
\[
    \widehat{\mu}_{n}-\mu_{0}=\frac{(\widehat{\alpha}_{n}-\alpha_{0})+\mu_{0}(\widehat{\beta}_{n}-\beta_{0})}{1-\widehat{\beta}_{n}}, \qquad \widehat{\kappa}_{n}-\kappa_{0}=-\frac{1}{\Delta_{n}}\log\big(1+\frac{\widehat{\beta}_{n}-\beta_{0}}{\beta_{0}}\big).
\]
By Step~3, $(1-\widehat{\beta}_{n})/\Delta_{n}=\kappa_{0}+O(\Delta_{n})+O_{P_{0}}(T_{n}^{-1/2})$. Moreover $\beta_{0}\to1$, and $(\sqrt{T_{n}}/\Delta_{n})(\widehat{\beta}_{n}-\beta_{0})^{2}=O_{P_{0}}(\Delta_{n}/\sqrt{T_{n}})$. Therefore
\[
    \sqrt{T_{n}}(\widehat{\theta}_{n}-\theta_{0})=D_{0}^{-\top}\frac{\sqrt{T_{n}}}{\Delta_{n}}\delta_{n}+o_{P_{0}}(1), \qquad D_{0}^{-\top}=
    \begin{pmatrix}
        1/\kappa_{0}&\mu_{0}/\kappa_{0}\\
        0&-1
    \end{pmatrix}.
\]

\emph{Step~5: conclusion.}
By \eqref{eq:deltalim} and \eqref{eq:IGamma}, $\sqrt{T_{n}}(\widehat{\theta}_{n}-\theta_{0})=D_{0}^{-\top}\Gamma^{-1}D_{0}^{-1}Z_{n}+o_{P_{0}}(1)=I_{0}^{-1}Z_{n}+o_{P_{0}}(1)$, which is \eqref{eq:asylin}.

For \eqref{eq:regular}, Theorem~\ref{thm:main-lan} and \eqref{eq:asylin} show that, under $P_{0}$,
\[
    \Big(\sqrt{T_{n}}(\widehat{\theta}_{n}-\theta_{0}),\log\frac{dP^{\mathrm{d},n}_{\theta_{T_{n}}(u_{n})}}{dP^{\mathrm{d},n}_{\theta_{0}}}\Big)\Longrightarrow\mathcal{N}\left(
    \begin{pmatrix}
        0\\-\frac{1}{2}u^{\top}I_{0}u
    \end{pmatrix},
    \begin{pmatrix}I_{0}^{-1}&u\\
        u^{\top}&u^{\top}I_{0}u
    \end{pmatrix}\right).
\]
By Le Cam's third lemma \citep[Chapter~6]{vdV98}, under $P^{\mathrm{d},n}_{\theta_{T_{n}}(u_{n})}$ we have $\sqrt{T_{n}}(\widehat{\theta}_{n}-\theta_{0})\Rightarrow\mathcal{N}_{2}(u,I_{0}^{-1})$. Since $\sqrt{T_{n}}(\theta_{T_{n}}(u_{n})-\theta_{0})=u_{n}\to u$, this is \eqref{eq:regular}.
For the minimax statement, choose $\|u_{n}\|\leq c$ that nearly attain the supremum (or the infimum), pass to a convergent subsequence, and apply \eqref{eq:regular}. The lower bound is the local asymptotic minimax theorem under the LAN property of Theorem~\ref{thm:main-lan}.
\end{proof}

\begin{proof}[Proof of Corollary~\ref{cor:uniformeff}]
We repeat the proof of Proposition~\ref{prop:explicit} at the base point $\theta_{n}$.
\begin{itemize}
    \item[(i)] The residual representation of Lemma~\ref{lem:residual} is exact under every parameter. 
    \item[(ii)] Lemma~\ref{lem:uerg}(iii) is uniform in $\theta\in K$; together with Lemma~\ref{lem:uerg}(i), it shows that the matrix $\Gamma_{n}$ of the proof of Proposition~\ref{prop:explicit} converges in $L^{1}(P_{\theta_{n}})$ to $\Gamma(\theta_{*})=\pi_{\theta_{*}}(\xi^{-2}vv^{\top})\succ0$.
    \item[(iii)] The proof of Lemma~\ref{lem:observable} uses only Lemma~\ref{lem:longtime-moments}, through \eqref{eq:uniform-moments} and \eqref{eq:c0incr}, and Proposition~\ref{prop:primitive-recovery}. Lemma~\ref{lem:longtime-moments} gives \eqref{eq:c0incr} uniformly in $\theta\in K$, and Lemma~\ref{lem:uconst}(i) replaces Proposition~\ref{prop:primitive-recovery}. Hence the observable central sequence at $\theta_{n}$ satisfies the bound of Lemma~\ref{lem:observable}, with $Z_{n}$ replaced by $Z_{n}(\theta_{n})$ and a constant $C_{K}$. 
    \item[(iv)] In Steps~3--5 of that proof, the lower bounds $1-e^{-\kappa\Delta_{n}}\geq\kappa_{-}\Delta_{n}/2$ and $\mu(1-e^{-\kappa\Delta_{n}})\geq\mu_{-}\kappa_{-}\Delta_{n}/2$ hold uniformly on $K$ for small $\Delta_{n}$, and $D_{\theta_{n}}\to D_{\theta_{*}}$.
\end{itemize}
This gives $\sqrt{T_{n}}(\widehat{\theta}_{n}-\theta_{n})=I(\theta_{*})^{-1}Z_{n}(\theta_{n})+o_{P_{\theta_{n}}}(1)$, and \eqref{eq:uasylin} follows from the continuity of $I$.

By \eqref{eq:uasylin} and Theorem~\ref{thm:ulan}, under $P_{\theta_{n}}$ the pair $(\sqrt{T_{n}}(\widehat{\theta}_{n}-\theta_{n}),\log\Lambda^{\mathrm{d}}_{n}(\theta_{n};u_{n}))$ converges jointly to a normal law on $\R^{2}\times\R$ with cross-covariance $I(\theta_{*})^{-1}I(\theta_{*})u=u$. Le Cam's third lemma then gives \eqref{eq:uregular}.

The uniform statement follows by contradiction. Otherwise there are $\varepsilon>0$, a subsequence, $\theta_{n}\in K$ and $\|u_{n}\|\leq c$ along which the difference exceeds $\varepsilon$. Passing to a further subsequence along which $\theta_{n}$ and $u_{n}$ converge contradicts \eqref{eq:uregular}, because $\theta\mapsto\E[\ell(Y_{\theta})]$ is continuous. For bowl-shaped $\ell$, the local asymptotic minimax theorem under Theorem~\ref{thm:ulan} provides the matching lower bound at each $\theta\in K$.
\end{proof}

\begin{remark}[Relation to maximum likelihood]\label{rem:mle}

Let $\widetilde{\theta}_{T}$ be the continuous-path maximum likelihood estimator, obtained by maximizing the likelihood over $(\kappa\mu,\kappa)\in\R^{2}$, which is explicit because the drift is affine in $(\kappa\mu,\kappa)$, and mapping the maximizer back to $(\mu,\kappa)$; set $\widetilde{\theta}_{T}=\theta^{\dagger}$ if the result lies outside $\Theta$. By ergodicity and the martingale law of large numbers, this happens with probability tending to zero. By Lemma~\ref{lem:information-positive} and the delta method, $\sqrt{T}(\widetilde{\theta}_{T}-\theta_{0})=I_{0}^{-1}H^{\theta_{0}}_{T}/\sqrt{T}+o_{P_{0}}(1)$, so \eqref{eq:asylin} and Proposition~\ref{prop:primitive-recovery} give $\sqrt{T_{n}}(\widehat{\theta}_{n}-\widetilde{\theta}_{T_{n}})\to0$ in $P_{0}$-probability: to first order, $\widehat{\theta}_{n}$ reproduces the continuous-observation MLE from discrete data. The exact discrete MLE is not explicit; under the LAN property of Theorem~\ref{thm:main-lan}, all regular efficient estimators are asymptotically equivalent to $\theta_{0}+I_{0}^{-1}Z_{n}/\sqrt{T_{n}}$ \citep[Chapter~8]{vdV98}, so $\widehat{\theta}_{n}$ is asymptotically equivalent to the exact MLE whenever the latter is regular and efficient, which we do not prove (Section~\ref{sec:conclusion}).
\end{remark}

\subsection{Information carried by the estimating function}
Write $U_{n}=\Ud(\theta_{0})$ and $\Sigma_{n}=\E_{0}[\Psi_{n}\Psi_{n}^{\top}]$. By Lemma~\ref{lem:observable} and Corollary~\ref{cor:info-recovery}, $\Sigma_{n}/T_{n}\to I_{0}\succ0$, so $\Sigma_{n}$ is invertible for large $n$. Define
\[
    I^{\Psi}_{n}=\E_{0}[U_{n}\Psi_{n}^{\top}]\Sigma_{n}^{-1}\E_{0}[\Psi_{n}U_{n}^{\top}].
\]
Then $\Ind-I^{\Psi}_{n}=\E_{0}[(U_{n}-\Pi_{n}\Psi_{n})(U_{n}-\Pi_{n}\Psi_{n})^{\top}]\succeq0$ with $\Pi_{n}=\E_{0}[U_{n}\Psi_{n}^{\top}]\Sigma_{n}^{-1}$, and this is the minimum over all deterministic matrices $A$ in the positive-semidefinite order. Thus $I^{\Psi}_{n}$ is the part of the exact discrete information that is carried by linear functions of $\Psi_{n}$. It is unchanged if $\Psi_{n}$ is replaced by $A\Psi_{n}$ for a nonsingular deterministic $A$. In particular, it is the same for the vector $N_{n}=D_{0}^{-1}\Psi_{n}$ of the closed-form normal equations. Since $\Psi_{n}$ is $\cG_{n}$-measurable, $\E_{0}[\Psi_{n}U_{n}^{\top}]=\E_{0}[\Psi_{n}(\Hd)^{\top}]$.

\begin{proposition}[First-order loss of the explicit estimating function]\label{prop:infoPsi}
Assume $\Delta_{n}\to0$ and $T_{n}\to\infty$. Then
\begin{equation}\label{eq:lossPsi}
    \frac{1}{T_{n}\Delta_{n}}\big(\Ind-I^{\Psi}_{n}\big)\longrightarrow\frac{1}{2}J_{0}, \qquad J_{0}=\pi_{0}\big(q_{0}q_{0}^{\top}\big),
\end{equation}
where
\[
    q_{0}(x)=\xi^{2}(x)c_{0}'(x)=\Big(-\frac{2\gamma\kappa_{0}}{x},~2\gamma-1-\frac{2\gamma\mu_{0}}{x}\Big)^{\top} .
\]
Moreover, $J_{0}\succ0$. By contrast, Theorem~\ref{thm:main-recovery} gives $T_{n}^{-1}\|\IcT-\Ind\|_{op}\leq C\Delta_{n}^{2}$.
\end{proposition}

\begin{proof}
Write $H=\Hd$, $U=U_{n}$, $\Psi=\Psi_{n}$, $R=H-U$ and $D=\Psi-U$. The vectors $\Psi$, $U$ and $D$ are $\cG_{n}$-measurable and $\E_{0}[R\mid\cG_{n}]=0$, so
\begin{equation}\label{eq:orth}
    \E_{0}[\Psi R^{\top}]=\E_{0}[UR^{\top}]=\E_{0}[DR^{\top}]=0 .
\end{equation}

\emph{Step~1: algebra.}
From $U=\Psi-D$ we get $\E_{0}[U\Psi^{\top}]=\Sigma_{n}-\E_{0}[D\Psi^{\top}]$ and $\E_{0}[UU^{\top}]=\Sigma_{n}-\E_{0}[D\Psi^{\top}]-\E_{0}[\Psi D^{\top}]+\E_{0}[DD^{\top}]$. Hence
\begin{equation}\label{eq:lossalg}
    \Ind-I^{\Psi}_{n}=\E_{0}[DD^{\top}]-\E_{0}[D\Psi^{\top}]\Sigma_{n}^{-1}\E_{0}[\Psi D^{\top}].
\end{equation}
Since $\Psi-H=D-R$, \eqref{eq:orth} and \eqref{eq:information-loss} give $\E_{0}[DD^{\top}]=\E_{0}[(\Psi-H)(\Psi-H)^{\top}]-(\IcT-\Ind)$ and
$\E_{0}[D\Psi^{\top}]=\E_{0}[(\Psi-H)\Psi^{\top}]$.

\emph{Step~2: the cross term is $O(T_{n}\Delta_{n})$.}
With $k_{n}$ as in the proof of Lemma~\ref{lem:observable},
\[
    \E_{0}\big[(\Psi-H)\Psi^{\top}\big]=\sum_{i=1}^{n}\int_{t_{i-1}}^{t_{i}}\E_{0}\big[(k_{n}(s)-c_{0}\xi(X_{s}))k_{n}(s)^{\top}\big]ds .
\]
Fix $i$ and $s\in(t_{i-1},t_{i}]$. The contribution of the factor $1-e^{-\kappa_{0}(t_{i}-s)}$ is $O(\Delta_{n})$, uniformly in $i$ and $s$. It remains to bound $\E_{0}[\xi^{2}(X_{s})(c_{0}(X_{s})-c_{0}(X_{t_{i-1}}))c_{0}(X_{t_{i-1}})^{\top}]$. For $y>0$ let $\phi_y(x)=\xi^{2}(x)(c_{0}(x)-c_{0}(y))$, so that $\phi_{y}(y)=0$ and $\mathcal{L}_{0}\phi_{y}=\mathcal{L}_{0}(\xi^{2}c_{0})-c_{0}(y)\mathcal{L}_{0}(\xi^{2})$ is a finite linear combination of real powers of $x$, with coefficients linear in $c_{0}(y)$. The localized It{\^o} formula and the Markov property at $t_{i-1}$ give
\[
    \E_{0}\big[\phi_{X_{t_{i-1}}}(X_{s})c_{0}(X_{t_{i-1}})^{\top}\big]=\E_{0}\Big[\int_{t_{i-1}}^{s}\mathcal{L}_{0}\phi_{y}(X_{r})\big|_{y=X_{t_{i-1}}}dr\cdot c_{0}(X_{t_{i-1}})^{\top}\Big],
\]
which is bounded by $C(s-t_{i-1})$ by \eqref{eq:uniform-moments}. Hence $\|\E_{0}[(\Psi-H)\Psi^{\top}]\|\leq CT_{n}\Delta_{n}$. Since $\|\Sigma_{n}^{-1}\|\leq C/T_{n}$ for large $n$, the second term in \eqref{eq:lossalg} is $O(T_{n}\Delta_{n}^{2})$.

\emph{Step~3: the leading term.}
Fix $i$ and $s\in(t_{i-1},t_{i}]$, and let $\delta_{s}=c_{0}(X_{s})-c_{0}(X_{t_{i-1}})$. As in Step~2, the part of $k_{n}(s)-c_{0}\xi(X_{s})$ that comes from $1-e^{-\kappa_{0}(t_{i}-s)}$ has $L^{4}$ norm $O(\Delta_{n})$, while $\|\xi(X_{s})\delta_{s}\|_{L^{2}}\leq C\Delta_{n}^{1/2}$ by \eqref{eq:c0incr}. Hence
\[
    \E_{0}\big[(\Psi-H)(\Psi-H)^{\top}\big]=\sum_{i=1}^{n}\int_{t_{i-1}}^{t_{i}}\E_{0}\big[\xi^{2}(X_{s})\delta_{s}\delta_{s}^{\top}\big]ds+O(T_{n}\Delta_{n}^{3/2}).
\]
Write $\delta_{s}=m_{s}+a_{s}$ with $m_{s}=\int_{t_{i-1}}^{s}c_{0}'\xi(X_{r})dW^{\theta_{0}}_{r}$ and $a_{s}=\int_{t_{i-1}}^{s}\mathcal{L}_{0}c_{0}(X_{r})dr$, so that $\|m_{s}\|_{L^{4}}\leq C(s-t_{i-1})^{1/2}$ and $\|a_{s}\|_{L^{4}}\leq C(s-t_{i-1})$. Using also $\|\xi^{2}(X_{s})-\xi^{2}(X_{t_{i-1}})\|_{L^{2}}\leq C(s-t_{i-1})^{1/2}$, the conditional It{\^o} isometry, and the $L^{2}$ increment bound for the power function $(c_{0}'\xi)(c_{0}'\xi)^{\top}$, we obtain
\begin{align*}
    \E_{0}\big[\xi^{2}(X_{s})\delta_{s}\delta_{s}^{\top}\big]&=\E_{0}\Big[\xi^{2}(X_{t_{i-1}})\int_{t_{i-1}}^{s}(c_{0}'\xi)(c_{0}'\xi)^{\top}(X_{r})dr\Big]+O((s-t_{i-1})^{3/2})\\
    &=(s-t_{i-1})\E_{0}\big[q_{0}q_{0}^{\top}(X_{t_{i-1}})\big]+O((s-t_{i-1})^{3/2}).
\end{align*}
Since $\int_{t_{i-1}}^{t_{i}}(s-t_{i-1})ds=\Delta_{n}^{2}/2$, integrating and summing over $i$ gives
\[
    \E_{0}\big[(\Psi-H)(\Psi-H)^{\top}\big]=\frac{T_{n}\Delta_{n}}{2}\cdot\frac{1}{n}\sum_{i=1}^{n}\E_{0}\big[q_{0}q_{0}^{\top}(X_{t_{i-1}})\big]+O(T_{n}\Delta_{n}^{3/2})=\frac{T_{n}\Delta_{n}}{2}J_{0}+o(T_{n}\Delta_{n}),
\]
by Lemma~\ref{lem:uerg}(iii), since the entries of $q_{0}q_{0}^{\top}$ are combinations of $x^{-2}$, $x^{-1}$ and $1$.

\emph{Step~4: conclusion.}
By Steps~1--3 and Theorem~\ref{thm:main-recovery}, $\Ind-I^{\Psi}_{n}=\frac{1}{2}T_{n}\Delta_{n}J_{0}+o(T_{n}\Delta_{n})+O(T_{n}\Delta_{n}^{2})$, which is \eqref{eq:lossPsi}. Finally, $z^{\top}q_{0}(x)=(2\gamma-1)z_{2}-2\gamma(\kappa_{0}z_{1}+\mu_{0}z_{2})/x$. If $z^{\top} J_{0}z=0$, this function vanishes $\pi_{0}$-almost everywhere, hence identically. Since $\gamma\neq1/2$, this forces $z_{2}=0$ and then $z_{1}=0$.
\end{proof}

\begin{remark}[Interpretation]\label{rem:mechanism}
\leavevmode
\begin{itemize}
    \item[(i)] \emph{Mechanism.} $\Psi_{n}$ uses only the conditional mean of $X_{t_{i}}$ given $X_{t_{i-1}}$. The exact likelihood also uses the dependence of the remaining features of the transition law on $\theta$, beginning with the conditional variance:
    \[
        \E_{\theta}\big[\big(X_{t+\Delta}-\alpha_{\theta}(\Delta)-\beta_{\theta}(\Delta)x\big)^{2}\mid X_{t}=x\big]=\xi^{2}(x)\Delta+\frac{1}{2}\Delta^{2}\big(\mathcal{L}_{\theta}\xi^{2}-2\kappa\xi^{2}\big)(x)+O(\Delta^{3}).
    \]
    The $\theta$-derivative of the logarithm of this quantity is of order $\Delta$. In a Gaussian approximation, it therefore carries information of order $\Delta$ per unit time, which is of the same order as the loss in Proposition~\ref{prop:infoPsi}. A quadratic martingale estimating function in the sense of~\citet{BS95} would use this conditional variance, which is not available in closed form for $\gamma\in(1/2,1)$; with a numerical approximation, the resulting estimator would no longer be explicit.
    \item[(ii)] \emph{An explicit illustration.} For the Ornstein--Uhlenbeck model $dX_{t}=-\kappa X_{t}dt+\sigma dW_{t}$ with only $\kappa$ unknown (formally $\gamma=0$), observed from its stationary law at spacing $\Delta$, the information per unit time carried by the least-squares estimating function and by the exact likelihood are, respectively,
    \[
	   \frac{\Delta e^{-2\kappa\Delta}}{1-e^{-2\kappa\Delta}}=\frac{1}{2\kappa}-\frac{\Delta}{2}+O(\Delta^{2}), \qquad \frac{1}{2\kappa}-\frac{\kappa\Delta^{2}}{6}+O(\Delta^{3}).
    \]
    The difference between these two information rates is $\Delta/2+O(\Delta^{2})$, agreeing with $\frac{1}{2}J_{0}\Delta$ since $q_{0}\equiv-1$ and $J_{0}=1$. The sampling loss relative to continuous observation is of order $\Delta^{2}$, in line with Theorem~\ref{thm:main-recovery}, and its coefficient $\kappa/6$ agrees with Remark~\ref{rem:sharp}.
    \item[(iii)] \emph{Relation to the literature.} In the fixed-$\Delta$ framework of \citet{Jac02}, small-$\Delta$ optimality concerns only the leading coefficient of the small-$\Delta$ expansion \citep[(2.10)]{Jac02}, and the next coefficient is not optimized in general. Proposition~\ref{prop:infoPsi} quantifies the corresponding effect for \eqref{eq:intro-model} in the high-frequency regime and in terms of the exact discrete information.
\end{itemize}
\end{remark}

\begin{remark}[Unknown volatility parameters]\label{rem:adaptive}
The estimator $\widehat{\theta}_{n}$ does not involve $\sigma$, and it uses $\gamma$ only through the weight $w(x)=x^{-2\gamma}$. This suggests that efficient drift estimation does not require knowledge of $(\sigma,\gamma)$. We only sketch the argument. Let $\widehat{\theta}_{n}(\gamma')$ denote the estimator with weight $x^{-2\gamma'}$. 

The residuals in Lemma~\ref{lem:residual} do not depend on $\gamma'$. Let $J\ni\gamma$ be a compact subinterval of $(1/2,1)$, and let $N_{n}(\gamma')$ and $\Gamma_{n}(\gamma')$ be defined as in \eqref{eq:normal} with $\xi^{-2}(x)$ replaced by $\sigma^{-2}x^{-2\gamma'}$. For each $\gamma'\in J$, $N_{n}(\gamma')$ is an exact martingale, and so are its first two derivatives in $\gamma'$, whose weights only acquire the factors $-2\log x$ and $4(\log x)^{2}$. By Lemma~\ref{lem:longtime-moments} their second moments are $O(T_{n})$ uniformly in $\gamma'\in J$, so that
\[
    \sup_{\gamma'\in J}\|\partial_{\gamma'}N_{n}(\gamma')\|\leq\|\partial_{\gamma'}N_{n}(\gamma)\|+\int_{J}\|\partial^{2}_{\gamma'}N_{n}(\gamma')\|d\gamma'=O_{P_{0}}(\sqrt{T_{n}}).
\]
Similarly, $\E_{0}[\sup_{\gamma'\in J}\|\partial_{\gamma'}\Gamma_{n}(\gamma')\|]$ is bounded and $\Gamma_{n}(\gamma)\to\Gamma\succ0$. Consequently, if $\widehat{\gamma}_{n}$ is any consistent estimator of $\gamma$, then $\sqrt{T_{n}}(\widehat{\theta}_{n}(\widehat{\gamma}_{n})-\widehat{\theta}_{n}(\gamma))=o_{P_{0}}(1)$, and the plug-in estimator also satisfies \eqref{eq:asylin}.

Uniform adaptivity with unknown diffusion parameters, and a joint LAN property for $(\mu,\kappa,\sigma,\gamma)$, which would require different tools because path laws with different diffusion parameters are mutually singular, are not addressed here.
\end{remark}

\subsection{Numerical illustration}\label{subsec:numerics}
We illustrate Propositions~\ref{prop:explicit} and~\ref{prop:infoPsi} with $\mu_{0}=\kappa_{0}=1$, $\sigma=0.5$, $\gamma=0.75$ and $x_{0}=1$. For these values, the diagonal entries of $I_{0}^{-1}$ are $0.261$ for $\mu$ and $2.196$ for $\kappa$. Each observation interval was split into ten substeps of length $h$, and paths were generated by
\[
    X_{s+h}=\mu_{0}+(X_{s}-\mu_{0})e^{-\kappa_{0}h}+\sigma X_{s}^{\gamma}\Big(\frac{1-e^{-2\kappa_{0}h}}{2\kappa_{0}}\Big)^{1/2}Z_{s} ,
\]
with independent standard normal $Z_{s}$. Without the safeguard described next, each update reproduces the conditional mean of Lemma~\ref{lem:residual} exactly, so the comparison below is not driven by the simulation of the drift. A step could in principle produce a nonpositive value, which the code would reflect; this safeguard was never activated in the reported runs, whose smallest simulated value was $0.127$.

Running $10$ and $20$ substeps on the same Brownian increments changed the mean and the variance of $\sqrt{T_{n}}(\widehat{\kappa}_{n}-\kappa_{0})$ by at most $0.01$ for $\Delta_{n}=0.1$ and $T_{n}\in\{400,1600\}$. Each entry is based on $2000$ replications, which gives standard errors of about $0.035$ for the means and $0.08$ for the variances in Table~\ref{tab:sim}. Code reproducing Table~\ref{tab:sim} is provided as Online Resource~1.

We compare three estimators of $\kappa$. The first is $\widehat{\kappa}_{n}$ from Section~\ref{subsec:estimator}. The second maximizes the Riemann-sum discretization $\sum_{i}(b_{\theta}/\xi^{2})(X_{t_{i-1}})(X_{t_{i}}-X_{t_{i-1}})-\frac{\Delta_{n}}{2}\sum_{i}(b_{\theta}^{2}/\xi^{2})(X_{t_{i-1}})$ of the continuous-time log-likelihood. It is based on the same weighted regression as $\widehat{\theta}_{n}$ but returns $\widehat{\kappa}^{E}_{n}=(1-\widehat{\beta}_{n})/\Delta_{n}$ instead of $-\log\widehat{\beta}_{n}/\Delta_{n}$. The third is the trajectory-fitting estimator of \citet{Masuda2005}, that is, the exact conditional mean with the unit weight $w\equiv1$; its asymptotic variance for $\kappa$ is $3.498$. For $\mu$, the first two estimators coincide, and all three have variances between $0.246$ and $0.263$.

\begin{table}[H]
\centering
\footnotesize
\setlength{\tabcolsep}{4pt}
\renewcommand{\arraystretch}{1.15}
\caption{Monte Carlo mean (M) and variance (V) of $\sqrt{T_{n}}(\widehat{\kappa}-\kappa_{0})$ over $2000$ replications. ``Prediction'' is the information-based approximation $[(I_{0}-\frac{1}{2}\Delta_{n}J_{0})^{-1}]_{\kappa\kappa}$,
motivated by Proposition~\ref{prop:infoPsi}; the asymptotic value is $[I_{0}^{-1}]_{\kappa\kappa}=2.196$.}\label{tab:sim}
\begin{tabular}{rrr|rr|rr|r|r}
\hline
& & & \multicolumn{2}{c|}{explicit $\widehat{\kappa}_{n}$} & \multicolumn{2}{c|}{Euler $\widehat{\kappa}^{E}_{n}$} & unit weight & \\
$T_{n}$ & $\Delta_{n}$ & $\sqrt{T_{n}}\Delta_{n}$ & M & V & M & V & V & Prediction\\
\hline
400  & 0.02 & 0.40 & 0.17 & 2.29 & $-0.03$ & 2.20 & 3.55 & 2.25\\
400  & 0.10 & 2.00 & 0.15 & 2.57 & $-0.83$ & 2.09 & 3.71 & 2.51\\
1600 & 0.02 & 0.80 & 0.07 & 2.22 & $-0.33$ & 2.14 & 3.52 & 2.25\\
1600 & 0.10 & 4.00 & 0.12 & 2.42 & $-1.83$ & 1.98 & 3.72 & 2.51\\
\hline
\end{tabular}
\end{table}

Table~\ref{tab:sim} shows three effects.
\begin{itemize}
\item[(i)] The explicit estimator has a small positive finite-sample bias, which decreases with $T_{n}$ and does not grow with $\sqrt{T_{n}}\Delta_{n}$. Its variance is close to $[I_{0}^{-1}]_{\kappa\kappa}$.
\item[(ii)] The Euler estimator has a bias close to $-\kappa_{0}^{2}\sqrt{T_{n}}\Delta_{n}/2$, because $(1-e^{-\kappa\Delta})/\Delta=\kappa-\kappa^{2}\Delta/2+O(\Delta^{2})$. This bias does not vanish unless $\sqrt{T_{n}}\Delta_{n}\to0$. Its variance is smaller by the delta-method factor $\beta_{0}^{2}=e^{-2\kappa_{0}\Delta_{n}}$, since $\widehat{\kappa}^{E}_{n}=(1-\widehat{\beta}_{n})/\Delta_{n}$ and $\widehat{\kappa}_{n}=-\log\widehat{\beta}_{n}/\Delta_{n}$ are functions of the same $\widehat{\beta}_{n}$; for example, $2.42e^{-0.2}\approx1.98$. This does not compensate for the bias: for $T_{n}=1600$ and $\Delta_{n}=0.1$, its mean squared error is about $5.3$, against $2.4$ for the explicit estimator.
\item[(iii)] The variance of the explicit estimator increases with $\Delta_{n}$, consistent with the information-loss expansion in Proposition~\ref{prop:infoPsi}, and the unit weight inflates it by 45--60\%, close to the asymptotic ratio $3.498/2.196\approx1.59$.
\end{itemize}

\section{Concluding remarks}\label{sec:conclusion}
The $CT_{n}\Delta_{n}^{2}$ score-recovery bound yields LAN of the exact sampled experiment with the continuous-observation information matrix, uniformly on compact parameter sets, for known $\sigma$ and $\gamma$, a fixed positive initial state and interior drift parameters. Because the drift is affine, a closed-form estimator attains the LAN bound in the same regime. Linear use of its estimating function incurs an additional information loss of order $\Delta_{n}$ per unit time. The matching lower bound for the exact information loss (Remark~\ref{rem:sharp}), exact-MLE asymptotics and unknown diffusion parameters (Remark~\ref{rem:adaptive}) require separate arguments.

\section*{Declarations}

\textbf{Funding} The second author was partially supported by JSPS KAKENHI Grant Numbers JP21K03358 and JST CREST JPMJCR14D7, Japan. The second author was supported by JSPS KAKENHI Grant Number JP16K00036.

\textbf{Competing interests} The authors have no competing interests to declare that are relevant to the content of this article.

\textbf{Data availability} No empirical data were used. The simulation results are reproducible using the code and random seeds supplied in Online Resource~1.

\textbf{Code availability} The Python code that reproduces Table~\ref{tab:sim}, including the random seeds used, is provided as Online Resource~1.

\textbf{Use of generative AI} During the preparation of this work, the authors used Claude (Anthropic), ChatGPT and Codex (OpenAI) to assist with literature searches, exploration and assessment of mathematical arguments, and manuscript drafting and revision. After using these tools, the authors reviewed and edited the content as needed and take full responsibility for the content of the published article.

\appendix
\renewcommand{\thesection}{A}
\refstepcounter{section}
\section*{Appendix}\label{app}
We record the scale--speed argument behind \eqref{eq:stationary-density}--\eqref{eq:ergodic-powers}, which also supplies the constants $\lambda_{\theta,0}$ and $\lambda_{\theta,\infty}$ used in Section~\ref{sec:ulan}, together with finite-horizon properties of the solution used in Sections~\ref{sec:score-law},~\ref{sec:recovery}, and~\ref{sec:explicit}, and a jointly measurable version of the one-step score. They are included for completeness, not claimed as new.

\subsection{Scale, speed, and stationary moments}\label{moments}
The infinitesimal generator of \eqref{eq:intro-model} is
\[
    \mathcal{L}_{\theta}f(x)=\kappa(\mu-x)f'(x)+\frac{1}{2}\sigma^{2}x^{2\gamma}f''(x),\qquad x>0.
\]
A scale density and the corresponding speed density,
up to positive multiplicative constants, are
\[
    \zeta_{\theta}'(x)=\exp\Big\{-\int_{1}^{x}\frac{2\kappa(\mu-z)}{\sigma^{2}z^{2\gamma}}\dd z\Big\}, \qquad m_{\theta}(x)=\frac{2}{\sigma^{2}x^{2\gamma}\zeta_{\theta}'(x)}.
\]
Direct integration gives
\[
    \int_{1}^{x}\frac{2\kappa(\mu-z)}{\sigma^{2}z^{2\gamma}}\dd z=\frac{2\kappa}{\sigma^{2}}\Big[\frac{\mu(x^{1-2\gamma}-1)}{1-2\gamma}-\frac{x^{2-2\gamma}-1}{2-2\gamma}\Big].
\]
Consequently $m_{\theta}$ is proportional to the density in \eqref{eq:stationary-density}. Put $\lambda_{\theta,0}=\frac{2\kappa\mu}{\sigma^{2}(2\gamma-1)}$, $\lambda_{\theta,\infty}=\frac{2\kappa}{\sigma^{2}(2-2\gamma)}$. The unnormalized speed density is
\begin{equation}\label{eq:appendix-speed}
    x^{-2\gamma}\exp\{-\lambda_{\theta,0}x^{-(2\gamma-1)}-\lambda_{\theta,\infty}x^{2-2\gamma}\}.
\end{equation}
Both constants are positive. The exponential factors in \eqref{eq:appendix-speed} dominate any polynomial singularity at zero and any polynomial growth at infinity; hence $\int_{0}^{\infty}x^{q}m_{\theta}(x)\dd x<\infty$ for every real $q$. Conversely, the scale density is proportional to $\exp\{\lambda_{\theta,0}x^{-(2\gamma-1)}+\lambda_{\theta,\infty}x^{2-2\gamma}\}$, whose integrals diverge at both boundaries. Together with strict positivity and nonexplosion, the scale-speed recurrence criterion gives positive recurrence and a unique invariant probability. The ergodic theorem applies to $x^{q}$ from every positive fixed initial state, proving \eqref{eq:ergodic-powers}.

\subsection{Finite-horizon regularity}\label{regularity}
\begin{lemma}[Positivity, moments and transition densities]\label{lem:finite-regularity}
For each $\theta\in\Theta$, equation~\eqref{eq:intro-model} has a unique positive nonexplosive strong solution. For all $T<\infty$ and $p>0$,
\[
    \E_{\theta}\Big[\sup_{t\leq T}X_{t}^{p}+\sup_{t\leq T}X_{t}^{-p}\Big]<\infty.
\]
For every $t>0$ and initial state $x>0$, the transition law of $X_{t}$ has a Lebesgue density on $(0,\infty)$.
\end{lemma}
\begin{proof}
Positivity and nonexplosion follow from \citet[Lemma~3.1]{Tsumurai2020}. We derive the supremum bounds from Lemma~\ref{lem:longtime-moments}, whose proof does not use them. Let $f(x)=x^{p}$ or $f(x)=x^{-p}$, and let $\tau_{m}$ be the exit time of $(m^{-1},m)$. By It{\^o}'s formula,
\[
    \sup_{t\leq T\wedge\tau_{m}}|f(X_{t})|\leq f(x_{0})+\int_{0}^{T}|\mathcal{L}_{\theta}f(X_{s})|ds+\sup_{t\leq T}\Big|\int_{0}^{t\wedge\tau_{m}}(\xi f')(X_{s})dW^{\theta}_{s}\Big|.
\]
Since $\mathcal{L}_{\theta}f$ and $\xi f'$ are finite linear combinations of real powers, Lemma~\ref{lem:longtime-moments} and the BDG inequality bound the expectation of the right-hand side by $f(x_{0})+\int_{0}^{T}\E_{\theta}\big[|\mathcal{L}_{\theta}f(X_{s})|\big]ds+C\big(\int_{0}^{T}\E_{\theta}\big[|(\xi f')(X_{s})|^{2}\big]ds\big)^{1/2}<\infty$, uniformly in $m$. Monotone convergence as $m\to\infty$ completes the proof of the moment bounds.

By \citet[Theorem~3.4]{Tsumurai2020}, $X_{t}\in\mathbb{D}^{1,2}$, with
\[
    D_{s}X_{t}=\sigma X_{t}^{\gamma}\exp\Big\{\int_{s}^{t}\Xi_{\theta}(X_{r})dr\Big\}\mathds{1}_{\{s\leq t\}}, \qquad \Xi_{\theta}(x)=-\frac{\kappa\mu\gamma}{x}-\kappa(1-\gamma)+\frac{\sigma^{2}\gamma(1-\gamma)}{2}x^{2\gamma-2}.
\]
Since $X_{t}>0$, we have $D_{s}X_{t}>0$ for $s\leq t$, so $\|DX_{t}\|_{L^{2}[0,t]}>0$ almost surely, and the Bouleau--Hirsch criterion \citep[Section~2.1]{Nualart2006} yields the existence of a density.
\end{proof}

\subsection{Measurable versions of the one-step score}\label{measurable}
Fix $t>0$ and $\theta$, let $P^{\theta}_{t}(x,B)$ be the transition kernel, and define the finite signed vector kernel $M^{\theta}_{t}(x,B)=\E^{\theta}_{x}[H^{\theta}_{t}\mathds{1}_{\{X_{t}\in B\}}]$. By \eqref{eq:segment-functional}, $H^{\theta}_{t}$ is a measurable functional of the positive continuous path (localization and limits handle unbounded $c_{\theta}$), and the solution family defines a measurable path kernel in the starting point; hence $M^{\theta}_{t}$ is a measurable signed kernel with $|M^{\theta}_{t,j}|(x,E)\leq \E^{\theta}_{x}[|H^{\theta}_{t,j}|]<\infty$. If $P^{\theta}_{t}(x,B)=0$, then $\mathds{1}_{\{X_{t}\in B\}}=0$ $P^{\theta}_{x}$-a.s., so $(M^{\theta}_{t,j})^{\pm}(x,\cdot)\ll P^{\theta}_{t}(x,\cdot)$ for every $x>0$. Since $\E=(0,\infty)$ is standard Borel, Doob's measurable Radon--Nikod{\'y}m theorem \citep[Chapter~V, Theorem~58]{DellacherieMeyer1982} yields jointly $\mathcal{E}\otimes\mathcal{E}$-measurable $s^{\pm}_{\theta,j}$ with $(M^{\theta}_{t,j})^{\pm}(x,dy)=s^{\pm}_{\theta,j}(t,x,y)P^{\theta}_{t}(x,dy)$. Then $s_{\theta}=s^{+}_{\theta}-{s}^{-}_{\theta}$ is a jointly measurable version of the one-step score, unique $P^{\theta}_{t}(x,dy)$-a.e. for each $x$, and $s_{\theta}(\Delta_{n},X_{t_{i-1}},X_{t_{i}})$ is a well-defined random vector. No joint measurability or continuity in $(t,\theta)$ is asserted.

\bibliographystyle{abbrvnat}
\bibliography{references}
\end{document}